\documentclass[11pt,reqno,a4paper]{amsart}
\usepackage{lmodern}
\usepackage{amssymb}

\usepackage{setspace}

\usepackage[hidelinks]{hyperref}
\usepackage[
  backend=biber,
  style=ext-numeric,
  natbib=true,
  maxbibnames=99,
  giveninits=true,
  url=false,
  isbn=false,
  doi=false,
  articlein=false,
  mincitenames=99,
  maxcitenames=100,
  sortcites=true,
  urldate=long,
  sorting=nyt
]{biblatex}
\DeclareFieldFormat{pages}{#1}

\usepackage[a4paper,top=2.4cm,bottom=2.4cm,left=2.2cm,right=2.2cm]{geometry}
\usepackage[shortlabels]{enumitem}

\allowdisplaybreaks

\usepackage{thmtools}
\usepackage{cleveref}

\newtheorem{theorem}             {Theorem}[section]
\newtheorem{lemma}     [theorem] {Lemma}
\newtheorem{definition}[theorem] {Definition}
\newtheorem{proposition}[theorem] {Proposition}
\newtheorem{claim}[theorem] {Claim}
\newtheorem{observation}[theorem] {Observation}

\crefname{observation}{observation}{observations}
\Crefname{observation}{Observation}{Observations}

\crefname{theorem}{theorem}{theorems}
\Crefname{theorem}{Theorem}{Theorems}
\crefname{claim}{claim}{claims}
\Crefname{claim}{Claim}{Claims}

\newenvironment{claimproof}
{\begin{proof}}
{\end{proof}}

\newcommand{\cA}{\mathcal{A}}
\newcommand{\cE}{\mathcal{E}}
\newcommand{\cG}{\mathcal{G}}
\newcommand{\cH}{\mathcal{H}}
\newcommand{\cI}{\mathcal{I}}
\newcommand{\cK}{\mathcal{K}}
\newcommand{\cS}{\mathcal{S}}
\newcommand{\cU}{\mathcal{U}}
\newcommand{\cT}{\mathcal{T}}
\newcommand{\cX}{\mathcal{X}}
\newcommand{\cY}{\mathcal{Y}}
\newcommand{\NN}{\mathbb{N}}
\newcommand{\PP}{\mathbb{P}}
\newcommand{\EE}{\mathbb{E}}
\newcommand{\eps}{\varepsilon}

\renewcommand{\leq}{\leqslant}
\renewcommand{\le}{\leqslant}
\renewcommand{\geq}{\geqslant}
\renewcommand{\ge}{\geqslant}
\renewcommand{\subset}{\subseteq}

\newcommand{\rarrow}{
  \xrightarrow[
    {\raisebox{.5mm}[1mm][0mm]
    {$\scriptstyle \rm$}}]{\raisebox{0.0mm}[0mm]
  {\,$\scriptstyle t$\,}}}

\newcommand{\nrarrow}{%
  \mathrel{\ooalign{%
    $\rarrow$\cr
    \hidewidth$\vcenter{\hbox{$\scriptstyle/$}}$\hidewidth\cr}}}

\newcommand{\citeauthordash}[1]{%
  \begingroup
  \DeclareDelimFormat{multinamedelim}{\textendash}%
  \DeclareDelimFormat{finalnamedelim}{\textendash}%
  \citeauthor{#1}%
  \endgroup
}

\begin{document}
\pagestyle{plain}
\thispagestyle{empty}
\footskip=30pt
\onehalfspacing

\title%
{Size-Ramsey for bounded-degree graphs via containers}

\author[M.~Campos]{Marcelo Campos}
\address{IMPA, Estrada Dona Castorina 110, Jardim Botânico, Rio de Janeiro, 22460-320, Brasil}
\email{\{marcelo.campos,\,joao.marciano\}@impa.br}

\author[G.~Dahia]{Gabriel Dahia}
\address{Institute of Mathematics, EPFL, Lausanne, Switzerland}
\email{gabriel.dahiafernandes@epfl.ch}

\author[J.~P.~Marciano]{João Pedro Marciano}

\author[G.~O.~Mota]{Guilherme~O.~Mota}
\address{Instituto de Matem\'atica, Estat\'{\i}stica e Ciência da Computação \\Universidade de S\~ao Paulo, Rua do Mat\~ao 1010\\05508--090~S\~ao Paulo, Brasil}
\email{mota@ime.usp.br}

\begin{abstract}
  For every fixed $\Delta \ge 3$ and $t \ge 2$, we prove that the size-Ramsey
  number of any $n$-vertex graph $H$ with maximum degree $\Delta$ satisfies
  \[
    \hat{r}_t(H) \leq n^{2-2/\Delta+O(\Delta^{-2})}.
  \]
  This result extends the previous bound of $n^{3/2+o(1)}$ for $\Delta = 3$ from
  two to any fixed number of colours, and improves the best known exponent for
  any $\Delta \ge 4$.

  Our method, which is based on a recent container lemma of
  \citeauthor{campos2026+containers}, also establishes that if
  $p \ge C N^{-2/(\Delta+2)}$ and $N \geq Cn$ for a constant $C > 0$, then with
  high probability every $t$-colouring of the edges of $G(N, p)$ has a colour
  class which contains every $n$-vertex graph with maximum degree $\Delta$.
  This is tight up to a constant factor, and resolves a conjecture of
  \citeauthor{conlon2026combinatorial}.

\end{abstract}

\maketitle
\onehalfspacing

\section{Introduction}

Given graphs $G$ and $H$, let $G \rarrow H$ denote the property that, in any
$t$-colouring of $E(G)$, there is a monochromatic copy of $H$.
\citet{erdos1978size} introduced the $t$-colour size-Ramsey number
$\hat{r}_t(H)$ of a graph $H$, defined as
$$
  \hat{r}_t(H) = \min\{e(G)\,:\, G\rarrow H\}.
$$
When $t = 2$, we abbreviate this to $\hat{r}(H)$.
One of the first important problems regarding this function was posed by
\citeauthor{erdos1981combinatorial}: to determine $\hat{r}(P_n)$, the
size-Ramsey number of the path on $n$ vertices~\cite{erdos1981combinatorial}.

\citet{beck1983size} resolved this question in a celebrated result, determining
that
$$
  \hat{r}(P_n) = O(n),
$$
and asked whether the size-Ramsey number of all bounded-degree graphs is linear
in the number of vertices~\cite{beck1990size}.
While his result has since been extended to various other families of
graphs~\cite{friedman1987expanding,haxell1995induced,berger2021size,kamcev2021size,draganic2022rolling},
\citet{rodl2000size} gave a negative answer to his general question: there
exists a constant $c > 0$ such that, for every sufficiently large $n$, some
$n$-vertex graph $H$ with $\Delta(H) = 3$ satisfies
\begin{equation}
  \label{eq:sizeRamseyRSLowerBound}
  \hat{r}(H) \geq n (\log n)^{c}.
\end{equation}
This bound led \citeauthor{rodl2000size} to ask whether there is $c > 0$ such
that, for all sufficiently large $n$, some $n$-vertex graph $H$ with
$\Delta(H) \le 3$ has
\begin{equation}
  \label{eq:sizeRamseyRSQuestionLower}
  \hat{r}(H) \geq n^{1+c},
\end{equation}
while every such $H$ has
\begin{equation}
  \label{eq:sizeRamseyRSQuestionUpper}
  \hat{r}(H) \leq n^{2-c}.
\end{equation}
Since then, \citet{tikhomirov2024bounded} improved
\eqref{eq:sizeRamseyRSLowerBound}, showing that in fact
$\hat{r}(H) \geq n \exp(c \sqrt{\log n})$ for some $c > 0$, but establishing
whether \eqref{eq:sizeRamseyRSQuestionLower} holds remains a major open
question.

The upper bound \eqref{eq:sizeRamseyRSQuestionUpper}, however, was resolved
affirmatively in a breakthrough of \citet{kohayakawa2011sparse}.
Using the sparse regularity method, they established that
$$
  \hat{r}_t(H) \leq n^{2-1/\Delta+o(1)}
$$
for all graphs $H$ on $n$ vertices with $\Delta(H) \le \Delta$.
This was later improved for $\Delta = 3$ to $O(n^{8/5})$ by
\citet{conlon2022size}, and then \citet{draganic2025size} showed that
$$
  \hat{r}(H) \le n^{3/2+o(1)},
$$
when $t = 2$ and $\Delta(H) = 3$, the best known result in this setting.
For general $t \ge 2$ and $\Delta \ge 4$, the best known bounds are due to
\citet{allen2022partition}, who proved that
\begin{equation}
  \label{eq:bestPreviousBoundsForRColoursAndMaxDeg}
  \hat{r}_t(H) \leq n^{2-1/(\Delta-1)+o(1)}.
\end{equation}
Our first main \namecref{stmt:sizeRamsey} improves
\eqref{eq:bestPreviousBoundsForRColoursAndMaxDeg}, the best bounds on
size-Ramsey numbers for all $t \ge 2$ and $\Delta \geq 4$, and generalises the
main result of~\cite{draganic2025size} for $\Delta = 3$ to $t$-colourings for
all $t \ge 2$.

\begin{restatable}[]{theorem}{SizeRamsey}
  \label{stmt:sizeRamsey}
  For all integers $\Delta \ge 3$ and $t \ge 2$, there exists $C > 0$ such that
  the following holds for every $n \in \NN$.
  If $H$ is an $n$-vertex graph with $\Delta(H) = \Delta$, then
  \begin{equation}
    \label{eq:sizeRamseyBound}
    \hat{r}_t(H) \leq C n^{2-\frac{2(\Delta-1)}{\Delta^2+\Delta-4}}(\log n)^3.
  \end{equation}
  In particular, $\hat{r}_t(H) \leq n^{2-2/(\Delta+2)-c}$ for some
  $c = c(\Delta) > 0$ and all sufficiently large $n$.
\end{restatable}

To prove \Cref{stmt:sizeRamsey}, we use a new and simpler approach to embed
linear-sized graphs into random graphs.
This is in contrast with all the previous proofs of bounds on size-Ramsey
numbers~\cite{kohayakawa2011sparse,conlon2022size,allen2022partition,draganic2025size}
of general graphs with bounded degree, which rely on the sparse regularity
method.
Another feature of these proofs is that they also give a corresponding
\emph{partition universality} result.

We refer to a graph as \emph{$(n, \Delta)$-universal} if it contains a copy of
$H$ for all $H$ satisfying $v(H) = n$ and $\Delta(H) = \Delta$, and we say that
$G$ is \emph{$(n, \Delta, t)$-partition universal} if for any $t$-colouring of
the edges of $G$ some colour class $G_i$, for $1 \leq i \leq t$, is
$(n, \Delta)$-universal.
\citet[Conjecture~2.9]{conlon2026combinatorial} recently made explicit the
natural conjecture that $N^{-2/(\Delta+2)}$ should be the threshold for $G(N,p)$
being $(n,\Delta,t)$-partition universal for all $\Delta \ge 2$.
The proof of this conjecture is our second main result.

\begin{restatable}[]{theorem}{UniversalColour}
  \label{stmt:universalColour}
  For all integers $\Delta \ge 2$ and $t \ge 2$, there exists $C > 0$ such that
  the following holds for every $n \in \NN$.
  If $N \geq Cn$ and $p \ge C N^{-2 / (\Delta+2)}$, then with high probability
  $G(N,p)$ is $(n, \Delta, t)$-partition universal.
\end{restatable}

Observe that \Cref{stmt:universalColour} directly implies a polynomial
improvement to the previously known bounds for the size-Ramsey numbers whenever
$\Delta \ge 5$ (cf.\ \cite{allen2022partition}).
We obtain a better bound for $\hat{r}_t(H)$ in \Cref{stmt:sizeRamsey} (the proof
of which also yields a partition universality result,
see~\Cref{sec:improvedSizeRamsey}) by using the random graph model introduced
by \citet{draganic2025size} instead of $G(N, p)$.

\Cref{stmt:universalColour} is also closely related to the random Ramsey theorem
of~\citet{rodl1995threshold}, which determines, for any fixed graph $H$, the
threshold for $G(N,p)\rarrow H$ as $N \to \infty$.
More precisely, define the \emph{maximum 2-density} of $H$ as
\begin{equation}
  \label{eq:m2Density}
  m_2(H) = \max\Bigg\{ \frac{e(F) - 1}{v(F) - 2}:~F \subset H,~v(F) \geq 3 \Bigg\}.
\end{equation}
In~\cite{rodl1993lower,rodl1995threshold}, \citeauthor{rodl1993lower} proved
that there exist $C, c > 0$ such that if $p \geq C N^{-1/m_2(H)}$, then with
high probability $G(N,p)\rarrow H$, while if $p \leq c N^{-1/m_2(H)}$ and $H$ is
not a forest, then with high probability $G(N,p) \nrarrow H$.
It then follows that \Cref{stmt:universalColour} is tight for
$G(N, p) \rarrow K_{\Delta+1}$, which explains why we cannot use the binomial
random graph to prove \Cref{stmt:sizeRamsey}.

Our methods also generalise the \citeauthordash{rodl1995threshold} random Ramsey
theorem.
To state this generalisation, call a graph
\emph{$(n, \Delta, \theta)$-universal} if it contains a copy of $H$ for all $H$
satisfying all of $v(H) = n$, $\Delta(H) = \Delta$ and $m_2(H) \leq \theta$.
\Cref{stmt:m2Universality}, our third main result, extends the
\citeauthordash{rodl1995threshold} random Ramsey theorem to graphs $H$ on a
number of vertices that can be linear in $N$.

\begin{theorem}
  \label{stmt:m2Universality}
  For all integers $\Delta \ge 2$ and $t \ge 2$, there exists $C > 0$ such that
  the following holds for every $n \in \NN$.
  For any $\theta \geq 1$ and $N \ge C n$,
  if~${p \ge C N^{-1/\theta}(\log N)^3}$, then with high probability every
  $t$-colouring of $G(N, p) = G_1 \cup \cdots \cup G_t$ contains a colour class
  $G_i$ that is $(n, \Delta, \theta)$-universal.
\end{theorem}

\Cref{stmt:m2Universality} implies \Cref{stmt:universalColour} up to a
polylogarithmic term in the $p$ lower bound.
To remove this extra term in the latter, we will separately embed
$K_{\Delta+1}$, making the argument more technical.
We have also decided not to optimise the polylogarithmic terms in
\Cref{stmt:sizeRamsey,stmt:m2Universality}.
This simplifies the exposition, and we also believe that these results hold
without any logarithmic term, something that our methods do not give.

The three theorems that we stated follow from the same general approach, with
the only difference being that in \Cref{stmt:sizeRamsey} and
\Cref{stmt:universalColour} we need to separately embed small graphs.
This approach is based on the method of hypergraph containers.
In the following, we describe the general method and give an overview of its
role in our proofs.

\subsection{Containers for almost linear-sized subgraphs}

Introduced independently by \citet{balogh2015independent} and
\citet{saxton2015hypergraph}, the method of hypergraph containers is an
extremely powerful and versatile technique in probabilistic and extremal
combinatorics.
Among the many applications of this method, the most relevant to our work are
those concerning the Ramsey properties of $G(N, p)$ and the study of its
$H$-free subgraphs.
In fact, if $v(H) = O(1)$, then all of our results were
known~\cite{rodl1995threshold,rodl1993lower,conlon2016combinatorial,schacht2016extremal},
and have simple proofs using the container
method~\cite{nenadov2016short,balogh2018method}.
Recent versions of the container
lemma~\cite{balogh2020efficient,campos2026towards} even extend these results to
all $H$ with $v(H) = N^{o(1)}$.

Our work extends these results to the setting of $v(H) = cN$ for fixed $c > 0$,
which was previously out of reach for the container method.
The formal statement of this extension, from which we deduce all of our results,
is the following container \namecref{stmt:containersForBddDegreeH}.
In what follows, we denote by $F[n]$ the $n$-blowup of a graph $F$, and we say
that a graph $H$ satisfying $v(H) \leq n$ and $\Delta(H) = \Delta$ is
$(n, \Delta)$-bounded.
Further recall that a graph $G$ is $m$-close to $F$-free if one can remove at
most $m$ edges from $G$ to obtain an $F$-free graph; otherwise we say that $G$
is $m$-far from $F$-free.
\begin{restatable}[]{theorem}{containersForBddDegreeH}
  \label{stmt:containersForBddDegreeH}
  For all $\Delta \in \NN$ with $\Delta \geq 2$ and $\alpha > 0$, there is
  $C > 0$ such that the following holds for any $n \in \NN$.
  There exists, for every $(n, \Delta)$-bounded graph $H \subset F[n]$ for some
  graph $F$, a collection of graphs $\cX$ on $N \geq C n$ vertices such that the
  following holds.
  \begin{enumerate}[(i)]
    \item $|\cX| \le \exp\!\Big( C N^{2-1/m_2(H)} \, (\log N)^3 \Big)$.\label{eq:collectionSize}
    \item For all $H$-free graphs $G \subset K_N$, there exists a graph
          $X \in \cX$ such that $G \subset X$.
          \label{item:containersContain}
    \item Every graph $X \in \cX$ is $\alpha \tbinom{N}{2}$-close to $F$-free.
          \label{item:containersAreCloseToFFree}
  \end{enumerate}
\end{restatable}

To prove \Cref{stmt:containersForBddDegreeH}, we rely on two technical inputs.
The first one is a new hypergraph container lemma, proved by
\citet{campos2026+containers}, that has a logarithmic dependence on the
uniformity and number of vertices.
Throughout, let $\cI(\cH)$ denote the collection of the independent sets of the
hypergraph $\cH$.
We also say that a hypergraph is $k$-bounded if all its edges have at most $k$
elements, and say that $\cY$ covers $\cH$ if for every $A \in E(\cH)$, there
exists a non-empty set $Y \in \cY$ with $Y \subset A$.

\begin{restatable}[{\cite[Theorem~1.1]{campos2026+containers}}]{theorem}{containersCoversLogDep}
  \label{stmt:containersCoversLogDep}
  Let $\cH$ be a $k$-bounded hypergraph on vertex set $V$.
  For every $q, \delta > 0$ satisfying $q < \delta < 1/2$, there exists a family
  $\cS \subseteq 2^{V}$ and functions
  \[
    f \colon \cI(\cH) \to \cS \qquad \text{and} \qquad g \colon \cS \to 2^{V}
  \]
  such that:
  \begin{enumerate}[(i)]
    \item \label{item:smallFingerprint}
          Each $S \in \cS$ has at most
          $2^{8} q \delta^{-1} \, |V| \, (\log |V|) (\log k)$ elements.

    \item \label{item:fingerprintsInsideContainersContain}
          For all $I \in \cI(\cH)$, we have $f(I) \subset I \subset g(f(I))$.

    \item \label{item:smallCover}
          For every $I \in \cI(\cH)$ and $X = g(f(I))$, there exists a
          hypergraph $\cY$ with
          \[
            w_q(\cY) := \sum_{A \in \cY} q^{|A|} \le \delta q|X|
          \]
          that covers $\cH[X]$.
  \end{enumerate}
\end{restatable}

To prove \Cref{stmt:containersForBddDegreeH}, we will apply
\Cref{stmt:containersCoversLogDep} with $\cH$ being the hypergraph where each
edge is a copy of $H \subset K_N$.
This will mean that $\cI(\cH)$ corresponds to subgraphs $G \subset K_N$ that are
$H$-free, and $\cY$ in \Cref{stmt:containersCoversLogDep}\ref{item:smallCover}
will be a collection of subsets of $E(K_N)$.
The second technical ingredient that we need is therefore a
``supersaturation''-type result that connects the conclusion in
\Cref{stmt:containersCoversLogDep}\ref{item:smallCover} to
\Cref{stmt:containersForBddDegreeH}\ref{item:containersAreCloseToFFree}.
To state this result, we first introduce some definitions.

Given a collection of edge subsets $\cY \subseteq 2^{E(K_N)}$, define
\[
  \cY_{y, \kappa} = \Big\{ Y \in \cY : v(G_Y) = y \quad \text{and} \quad c(G_Y) = \kappa \Big\},
\]
where $G_Y$ denotes the graph on vertex set $\bigcup_{e \in Y} e$ and edge set
$Y$, and $c(G_Y)$ is the number of connected components of the graph $G_Y$.
We say that an embedding $\phi: H \to X$ is $\cY$-\emph{avoiding} if for every
non-empty $Y \in \cY$, we have $Y \not \subseteq E(H')$ for $H' = \phi(H)$.
With these definitions, we can state the supersaturation
\namecref{stmt:supsatFamily} that we prove.

\begin{restatable}[]{lemma}{supsatFamily}
  \label{stmt:supsatFamily}
  For any $\Delta \ge 2$ and $\alpha > 0$, there exists $C \geq 1$ such that the
  following holds for all graphs $F$ and all $n \in \NN$ and $N \geq Cn$.
  If graphs $X, H$ and $\cY \subseteq 2^{E(X)}$ satisfy
  \begin{enumerate}[(i)]
    \item $|\cY_{y,\kappa}| \leq n^{y-\kappa+1}$ for all $y, \kappa \in \NN$,

    \item $H$ is $(n, \Delta)$-bounded with $H \subset F[n]$, and
          \label{item:HContainedInFBlowup}

    \item $X$ has $N$ vertices and is $\alpha\tbinom{N}{2}$-far from $F$-free,
          \label{item:XFarFromFFree}
  \end{enumerate}
  then there exists a $\cY$-avoiding embedding $\phi : H \to X$.
\end{restatable}

The proof of this \namecref{stmt:supsatFamily} uses the regularity method, and
inductively counts embeddings of $H$ that avoid the fixed family $\cY$.
Intuitively, this approach succeeds because $X$ is $\alpha \tbinom{N}{2}$-far
from $F$-free, so its reduced graph $R$ has a (possibly degenerate) copy of $F$.
It follows that there are many ways to embed $H$ using the parts of the regular
partition of $X$ that correspond to the vertices of $F$ in $R$.
In particular, the number of these embeddings is sufficient to avoid the edge
subsets $Y \in \cY$.

\subsection{Organisation of the paper}

In the next section, we present the proof of \Cref{stmt:m2Universality} using
\Cref{stmt:containersForBddDegreeH}.
This presents the overall framework that is used in all the proofs, but the
proof of \Cref{stmt:m2Universality} is less technical than the others, so it
makes for a gentle introduction to the method.

In \Cref{sec:supsat}, we prove our main technical result,
\Cref{stmt:supsatFamily}.
\Cref{sec:containers} is dedicated to showing how the container
\namecref{stmt:containersForBddDegreeH}, \Cref{stmt:containersForBddDegreeH},
follows from \Cref{stmt:containersCoversLogDep}, the hypergraph container lemma
of \citeauthor{campos2026+containers}, combined with \Cref{stmt:supsatFamily}.
The remaining sections, \Cref{sec:conlonConjecture,sec:improvedSizeRamsey},
are dedicated to proving \Cref{stmt:universalColour,stmt:sizeRamsey},
respectively, as consequences of \Cref{stmt:containersForBddDegreeH}.

\section{Extending the random Ramsey theorem}
\label{sec:proofWithLog}

In this section, we will prove \Cref{stmt:m2Universality} as an application of
\Cref{stmt:containersForBddDegreeH}.
To do so, we will combine \Cref{stmt:containersForBddDegreeH} with the following
simple \namecref{stmt:ramseyAndTuranSupsat} about graphs that are close to
$K_{\Delta+1}$-free.
Its proof combines Tur\'{a}n's theorem with Ramsey's theorem for the clique
$K_{\Delta+1}$.
We denote by $R_t(d)$ the $t$-colour diagonal Ramsey number.
\begin{lemma}
  \label{stmt:ramseyAndTuranSupsat}
  Let $N, t, \Delta \in \NN$ satisfying $\Delta \geq 2$ and $N$ sufficiently
  large, let $\alpha > 0$, and let $G$ be a graph on $N$ vertices.
  If there exist graphs $G_1, \ldots, G_t$ on $N$ vertices that are
  $\alpha \binom{N}{2}$-close to $K_{\Delta+1}$-free such that
  $G \subset \bigcup_{i=1}^t G_i$, then
  \begin{equation}
    \label{eq:ramseyAndTuranSupsat}
    e(G) \le \left( 1 - \frac{1}{R_t(\Delta + 1)} + \alpha t \right) \binom{N}{2}.
  \end{equation}
\end{lemma}

\begin{proof}
  Define $G' = G_1' \cup \cdots \cup G_t'$, where each $G_i'$ is a maximum
  $K_{\Delta+1}$-free subgraph of $G_i$, and consider a $t$-edge colouring
  $\chi$ of $G'$ that gives colour $i$ to any edge in $E(G_i')$, for each
  $i \in [t]$.
  Since each $G_i'$ is $K_{\Delta+1}$-free, $\chi$ contains no monochromatic
  copies of $K_{\Delta+1}$.
  Thus, $G'$ contains no clique of size $R_t(\Delta + 1)$, the Ramsey number for
  $t$ colours, and Tur\'{a}n's theorem implies that
  \begin{equation}
    \label{eq:turanPlusRamsey}
    e(G') \le \left( 1 - \frac{1}{R_t(\Delta + 1) - 1} \right)\frac{N^2}{2}
          \le \left( 1 - \frac{1}{R_t(\Delta + 1)} \right)\binom{N}{2},
  \end{equation}
  where the last inequality holds for sufficiently large $N$.
  Now, since $G \subset \bigcup_{i=1}^t G_i$ and every $G_i$ is
  $\alpha \binom{N}{2}$-close to $K_{\Delta+1}$-free, we have
  $$
    e(G) \le e(G') + \sum_{i=1}^t \big( e(G_i) - e(G_i') \big)
         \leq e(G') + \alpha t\binom{N}{2},
  $$
  which, together with \eqref{eq:turanPlusRamsey}, completes the proof.
\end{proof}

We can now prove \Cref{stmt:m2Universality} by taking a union bound over
containers and applying \Cref{stmt:ramseyAndTuranSupsat}.

\begin{proof}[Proof of \Cref{stmt:m2Universality}]
  Fix $\Delta$ and $t$, let $\alpha = \alpha(\Delta, t) > 0$ be sufficiently
  small and let $C > 0$ be given by an application of
  \Cref{stmt:containersForBddDegreeH} with $\Delta$ and $\alpha$.
  Let $C' = C'(\alpha, C)$ be sufficiently large, fix $\theta \geq 1$ and
  let~${p \ge C' N^{-1/\theta} (\log N)^3}$ for $N \ge C' n$.
  Taking $F = K_{\Delta+1}$, notice that any $(n,\Delta)$-bounded graph $H$
  satisfies $H \subset K_{\Delta+1}[n]$, so we may apply
  \Cref{stmt:containersForBddDegreeH}.
  This results in a collection $\cX_H$ of containers satisfying items
  \ref{eq:collectionSize}--\ref{item:containersAreCloseToFFree} for each
  $(n,\Delta)$-bounded graph $H$.

  Define
  \[
    \cG = \Big\{ G \subset K_N : G \text{ is $H$-free for some $(n, \Delta)$-bounded graph $H$ with $m_2(H)\leq \theta$} \Big\}
  \]
  and let
  $$
    \cX = \bigcup_H \cX_H
  $$
  where the union is over all $(n,\Delta)$-bounded graphs $H$ with
  $m_2(H) \leq \theta$.
  Observe that \Cref{stmt:containersForBddDegreeH}\ref{eq:collectionSize} yields
  \begin{equation}
    \label{eq:sizeOfFamily}
    |\cX| \le \sum_H |\cX_H|
          \le n^{\Delta n} \exp(C N^{2-1 / \theta} (\log N)^3)
  \end{equation}
  as there are at most $n^{\Delta n}$ graphs $H$ that are $(n,\Delta)$-bounded.
  From \Cref{stmt:containersForBddDegreeH}\ref{item:containersContain}, we have
  \begin{equation}
    \label{eq:usedThatContainersContain}
    \PP\left( \exists\, G_1,\ldots, G_t \in \cG : G(N, p) \subset \bigcup_{i=1}^t G_i \right) \leq \PP\left( \exists\, X_1,\ldots, X_t \in \cX : G(N, p) \subset \bigcup_{i=1}^t X_i \right)
  \end{equation}
  and our goal now is to show that
  $$
    \PP\left( G(N, p) \subset \bigcup_{i=1}^t X_i \right)
  $$
  is sufficiently small for each possible $X_1, \ldots, X_t \in \cX$.

  Fix $X_1, \ldots, X_t \in \cX$ and let
  $$
    X = X_1 \cup \cdots \cup X_t.
  $$
  By \Cref{stmt:containersForBddDegreeH}\ref{item:containersAreCloseToFFree},
  each $X_i$ is $\alpha \binom{N}{2}$-close to $K_{\Delta+1}$-free, and thus we
  can apply \Cref{stmt:ramseyAndTuranSupsat} with $G = X$.
  It then follows from \eqref{eq:ramseyAndTuranSupsat} and $\alpha$ being
  sufficiently small that
  $$
    e(X) \le \left( 1 - \frac{1}{R_t(\Delta + 1)} + \alpha t \right) \binom{N}{2}
         \le \left( 1 - \alpha t \right) \binom{N}{2},
  $$
  which in turn implies that
  \begin{equation}
    \label{eq:GnpBoundForFixedContainer}
    \PP\bigg( G(N, p) \subset \bigcup_{i=1}^t X_i \bigg)
    \le (1 - p)^{\binom{N}{2}-e(X)}
    \le \exp\!\left( -\alpha t N^2 p / 4 \right)
  \end{equation}
  for $X_1, \ldots, X_t \in \cX$.
  We can now take a union bound over $\cX$, combining \eqref{eq:sizeOfFamily}
  with \eqref{eq:GnpBoundForFixedContainer}, to obtain
  \begin{equation}
    \label{eq:this}
    \PP\left( \exists\, X_1,\ldots, X_t \in \cX : G(N, p) \subset \bigcup_{i=1}^t X_i \right) \le \exp\!\Big( t \, n \, \Delta \log n + C t N^{2-1/\theta} \, (\log N)^3 - \alpha t N^2 p/4 \Big).
  \end{equation}
  Substituting \eqref{eq:this} back in \eqref{eq:usedThatContainersContain} and
  simplifying, we conclude that
  $$
    \PP\left( \exists\, G_1,\ldots, G_t \in \cG : G(N, p) \subset \bigcup_{i=1}^t G_i \right)
    \leq \exp\!\big( - \alpha C' t N^{2-1/\theta} (\log N)^3 / 8 \big)
    =    o(1)
  $$
  by our choice of ${p \ge C' N^{-1/\theta} (\log N)^3}$ with $C'$ sufficiently
  large.
  Noting that $C'$ depends only on $C$ and $\alpha$, and that those depend only
  on $\Delta$ and $t$, we relabel $C'$ to $C$ and complete the proof.
\end{proof}

\section{Supersaturation via counting embeddings}
\label{sec:supsat}

In this \namecref{sec:supsat} we prove \Cref{stmt:supsatFamily}, which we
restate below for convenience.
We use this \namecref{stmt:supsatFamily} to obtain
\Cref{stmt:containersForBddDegreeH}: it relates condition \ref{item:smallCover}
on covers $\cY$ given by \Cref{stmt:containersCoversLogDep}, the container lemma
of \citet{campos2026+containers}, to the (easier to work with) condition of $X$
being far from $F$-free.
Recall that earlier we defined that an embedding $\phi: H \to X$ is
$\cY$-\emph{avoiding} if for every non-empty $Y \in \cY$, we have
$Y \not \subseteq E(H')$ for $H' = \phi(H)$.
Further recall that, for $\cY \subseteq 2^{E(K_N)}$, we define
\[
  \cY_{y, \kappa} = \Big\{ \, Y \in \cY\ :\ v(G_Y) = y \quad \text{and} \quad c(G_Y) = \kappa\, \Big\},
\]
where $G_Y$ denotes the graph on vertex set $\bigcup_{e \in Y} e$ and edge set
$Y$, and $c(G_Y)$ is the number of connected components of $G_Y$.

\supsatFamily*

The proof of \Cref{stmt:supsatFamily} starts by fixing $\eps,\delta > 0$
depending on $\Delta$ and $\alpha$ towards an application of Szemerédi's
regularity lemma, \Cref{stmt:reg} below.
Recall that a pair of non-empty and disjoint sets $U, W \subseteq V(X)$ is
\emph{$\eps$-regular} if all $U' \subseteq U$ with $|U'| \geq \varepsilon|U|$
and $W' \subseteq W$ with $|W'| \geq \varepsilon|W|$ satisfy
\[
  \Bigg|\frac{e_X(U',W')}{|U'|\,|W'|} - \frac{e_X(U, W)}{|U|\,|W|}\Bigg| \leq \eps,
\]
where $e_X(U, W)$ stands for the number of edges of $X$ between $U$ and $W$.

\begin{theorem}[{\cite[Theorem~1.18]{KoSi96}}]
  \label{stmt:reg}
  For every $\eps > 0$ and $m \in \NN$, there exists $M \geq m$ such that any
  $N$-vertex graph~$X$ admits a partition
  $V(X) = V_0 \cup V_1 \cup \cdots \cup V_\ell$ satisfying
  \begin{enumerate}[(i)]
    \item $m \leq \ell \leq M$,\label{reg:i}
    \item $|V_0| \leq \eps N$ and $|V_1| = \cdots = |V_\ell|$, and\label{reg:ii}
    \item all but at most $\eps \ell^2$ pairs $(V_i,V_j)$ with
          $1 \leq i < j \leq \ell$ are $\eps$-regular.\label{reg:iii}
  \end{enumerate}
\end{theorem}

After applying \Cref{stmt:reg}, we define the reduced graph $R$ to have vertex
set $[\ell]$, where each vertex $i \in [\ell]$ corresponds to $V_i$.
We then draw an edge in $R$ between $i$ and $j$ whenever $(V_i,V_j)$ is
$\eps$-regular and $\delta$-dense in $X$, that is,
$e_X(V_i,V_j) \ge \delta |V_i| \, |V_j|$.
Via a standard argument (see \Cref{stmt:focusOnParts}), we deduce from the
assumption that $X$ is far from $F$-free that there exists a (possibly
degenerate) copy of $F$ in $R$, which we call $K$.
Note that, for all $uv \in E(K)$, the pair $(V_u, V_v)$ is $\eps$-regular and
$\delta$-dense in $X$.

The fact that $F \subset K[t]$ for some $t \in \NN$ and $H \subset F[n]$ will
give us a graph homomorphism $\psi : H \to K$.
We will use this $\psi$ to embed every vertex $u \in V(H)$ in $V_{\psi(u)}$.
In the proof of \Cref{stmt:supsatFamily}, we will see that $\psi$ is such that
$|\psi^{-1}(v)| \leq (1 - \delta) |V_v|$ for every $v \in V(K)$.
Concretely, this means that every embedding $\phi : H \to X$ that embeds
$u \in V(H)$ in $V_{\psi(u)}$ leaves at least a $\delta$ proportion of the
elements in $V_{\psi(u)}$ ``unassigned''.

\Cref{stmt:technicalEmbedding} then establishes that these conditions suffice to
extend an embedding one vertex at a time while keeping it $\cY$-avoiding.
We state this part of the argument as a standalone
\namecref{stmt:technicalEmbedding}, since we believe it will be useful for other
applications.

\begin{proposition}
  \label{stmt:technicalEmbedding}
  For any $\Delta \in \NN$ and $\delta > 0$, there exists $0 < \eps < \delta$
  such that the following holds for all sufficiently large $s \in \NN$, all
  $n \in \NN$, and all graphs $K$, $X$ and $\cY \subseteq 2^{E(X)}$.
  Assume that
  \begin{enumerate}[(i)]
    \item $|\cY_{y,\kappa}| \leq (\eps s)^{y-\kappa+1}$ for all
          $y, \kappa \in \NN$,
          and\label{item:numberOfYWithVerticesAndComponents}
    \item there are disjoint subsets $V_1,\ldots ,V_{v(K)} \subset V(X)$ of size
          $s$ such that, for all $ij \in E(K)$, the pair $(V_i,V_j)$ is
          $\eps$-regular and $\delta$-dense in
          $X$.\label{item:epsRegAndDeltaDense}
  \end{enumerate}
  For every $(n, \Delta)$-bounded graph $H$, if there is a homomorphism
  $\psi : H \to K$ satisfying
  \begin{equation}
    \label{eq:homoSmall}
    |\psi^{-1}(v)| \leq (1 - \delta) s = (1 - \delta) |V_v|
  \end{equation}
  for every $v \in V(K)$, then there exists a $\cY$-avoiding embedding
  $\phi : H \to X$.
\end{proposition}

Assuming \Cref{stmt:technicalEmbedding}, the proof of \Cref{stmt:supsatFamily}
is a straightforward application of the regularity method.

\begin{proof}[Proof of \Cref{stmt:supsatFamily} assuming \Cref{stmt:technicalEmbedding}]
  Fix $\Delta \in \NN$, $0 < \alpha < 1$ and the graph $F$.
  Let $\delta = \alpha/16$ and let $\eps$ be given by
  \Cref{stmt:technicalEmbedding}.
  Applying \Cref{stmt:reg} with $\eps$, $m = 1/\eps$ and $X$ given in the
  statement, we obtain $M,\ell \in \NN$ with $1/\eps \leq \ell \leq M$ and a
  partition $V(X) = V_0 \cup V_1 \cup \cdots \cup V_\ell$.
  We first prove the following \namecref{stmt:focusOnParts}, whose proof is
  essentially that of the graph removal lemma.

  \begin{claim}
    \label{stmt:focusOnParts}
    There exists a map $\varrho:V(F) \to[\ell]$ such that for all $uv \in E(F)$
    the pair $(V_{\varrho(u)},V_{\varrho(v)})$ is $\eps$-regular and
    $\delta$-dense in $X$.
  \end{claim}

  \begin{claimproof}
    Let $X'$ be the spanning subgraph of $X$ obtained by removing all edges that
    are incident to $V_0$, within the classes $V_i$ for every
    $1 \le i \le \ell$, between non $\eps$-regular pairs, or between pairs
    $(V_i,V_j)$ with density less than $\delta$ in $X$.
    Note that, by our choice of $\eps < \delta = \alpha/16$, at most
    \begin{equation*}
      (3\eps + \delta)N^2 < \alpha \binom{N}{2}
    \end{equation*}
    edges are removed, so it follows from
    \Cref{stmt:supsatFamily}\ref{item:XFarFromFFree} that $X'$ still contains a
    copy of $F$.

    By the definitions of $X'$, if $uv \in X'[V_i,V_j]$ then $(V_i,V_j)$ is
    $\eps$-regular and $\delta$-dense.
    Now, given a copy $F'$ of $F$ in $X'$, let $\varphi:F \to F'$ be an
    isomorphism and define $\varrho : V(F) \to [\ell]$ by $\varrho(u) = j$ if
    $\varphi(u) \in V_j$.
    We conclude the proof of the \namecref{stmt:focusOnParts} by observing
    that whenever $uv \in E(F)$, we have $\varphi(u)\varphi(v) \in E(X')$ and
    therefore $(V_{\varrho(u)},V_{\varrho(v)})$ is $\eps$-regular and
    $\delta$-dense.
  \end{claimproof}

  Let $K$ be the graph with $V(K) = \varrho(V(F))$ and
  $\varrho(u)\varrho(v) \in E(K)$ if $uv \in E(F)$.
  Since $H \subset F[n]$, there exists a homomorphism $\varphi:H \to F$, so we
  let $\psi = \varrho \circ \varphi:H \to K$.
  Towards an application of \Cref{stmt:technicalEmbedding}, let
  $s = |V_i| \geq N/(2M)$, for $i \neq 0$.
  First, observe that choosing $C \ge 2 M / \eps$, we have
  $n \leq \eps N/(2M) \leq \eps s$ and then
  $$
    |\cY_{y,\kappa}| \leq n^{y-\kappa+1} \leq (\eps s)^{y-\kappa+1}.
  $$
  We also have, for all $v \in V(K)$, that
  $|\psi^{-1}(v)| \leq n \leq (1 - \delta)s$, and in general $s$ can be made
  sufficiently large in terms of $\Delta$, $\delta$ and $\eps$ by taking larger
  (but still depending only on these) $C \ge 1$.
  Finally, \Cref{stmt:focusOnParts} and the definition of $K$ ensure that, for
  all $ij \in E(K)$, the pair $(V_i,V_j)$ is $\eps$-regular and $\delta$-dense.
  Applying \Cref{stmt:technicalEmbedding} yields the $\cY$-avoiding embedding
  $\phi : H \to X$ and completes the proof.
\end{proof}

We now proceed to prove \Cref{stmt:technicalEmbedding}.
The proof proceeds by induction on the size of $U \subset V(H)$, counting
embeddings $\varphi : H[U] \to X$ that are $\cY$-avoiding and satisfy
$\varphi(u) \in V_{\psi(u)}$ for every ${u \in U}$.
First, we will establish by a standard regularity embedding argument, in
\Cref{stmt:generalExtensionCount}, that there is $c = c(\delta, \Delta)$ such
that there are $c s$ ways to extend an embedding $\varphi' : H[U'] \to X$ to
$\varphi : H[U] \to X$, where $U' \subsetneq U$.
The more interesting part of the argument proves that there are few embeddings
$\varphi$ that are not $\cY$-avoiding.
For this we use that $\cY$ is suitably small and our induction hypothesis for
counting embeddings.

\begin{proof}[Proof of \Cref{stmt:technicalEmbedding}]
  In what follows, we build the desired $\cY$-avoiding embedding $\phi:H \to X$,
  embedding vertices $v \in V(H)$ in part $V_{\psi(v)}$, one by one.
  To state the inductive invariant that we keep while building $\phi$, define,
  for every $U \subseteq V(H)$, the collection $\Phi(U)$ of embeddings
  $\varphi:H[U] \to X$ as
  \begin{equation*}
    \Phi(U) = \Big\{ \varphi: \varphi\text{ is $\cY$-avoiding and $\varphi(u) \in V_{\psi(u)}$ for every $u\in U$} \Big\}.
  \end{equation*}
  Letting $\sigma(U) = |\Phi(U)|$ for every $U \subset V(H)$, note that
  $\sigma(V(H)) \geq 1$ readily implies the conclusion of the
  \namecref{stmt:technicalEmbedding}.

  Now set
  \begin{equation}
    \label{eq:choiceOfEps}
    \beta = \left( \frac{\delta}{8} \right)^{\Delta+1}\, \qquad \text{and} \qquad \eps
          = \frac{\beta^2}{16\Delta}.
  \end{equation}
  We will prove by induction that, for every $U \subset V(H)$ and $u \in U$, we
  have
  \begin{equation}
    \label{eq:inductionNew}
    \sigma(U) \geq \beta s \, \sigma(U \setminus \{u\}).
  \end{equation}
  Observing that $\sigma(\emptyset) = 1$ and iterating~\eqref{eq:inductionNew},
  we obtain
  \begin{equation*}
    \sigma(V(H)) \geq (\beta s)^{v(H)} \geq 1,
  \end{equation*}
  where the inequality holds because $s$ is sufficiently large in terms of
  $\delta$ and $\Delta$.
  Therefore, to finish the proof of the \namecref{stmt:technicalEmbedding}, it
  suffices to establish~\eqref{eq:inductionNew}.

  Fix $U \subset V(H)$ and $u_* \in U$, and define $U' = U \setminus \{u_*\}$.
  Assume, by recursively applying \eqref{eq:inductionNew} to subsets of $U'$,
  that
  \begin{equation}
    \label{eq:restriction}
    \sigma(U' \setminus W)
    \leq      (\beta s)^{-|W|} \, \sigma(U') \qquad \text{for every }W
    \subseteq U'.
  \end{equation}
  In what follows, we say that $\varphi : H[U] \to X$ extends
  $\varphi' \in \Phi(U')$ if $\varphi|_{U'} = \varphi'$.

  \begin{claim}
    \label{stmt:generalExtensionCount}
    At least half of $\varphi' \in \Phi(U')$ have at least $4 \beta s$
    extensions $\varphi : H[U] \to X$ that embed $u_*$ in $V_{\psi(u_*)}$.
    In particular, there are at least
    \begin{equation}
      \label{eq:generalExtensionCount}
      2 \beta s \, \sigma(U')
    \end{equation}
    such embeddings $\varphi : H[U] \to X$.
  \end{claim}

  \begin{claimproof}
    Fix an arbitrary ordering of $N_H(u_*) \cap U' = \{w_1,\ldots,w_k\}$.
    Given $\varphi' \in \Phi(U')$, note that if we want to extend it to
    $\varphi : H[U] \to X$, the image of $u_*$ in $V_{\psi(u_*)}$ must not be
    any of $\varphi'(U')$, so let
    \begin{equation*}
      A_{\varphi'}^{(0)} = V_{\psi(u_*)} \setminus \varphi'(U').
    \end{equation*}
    Additionally, $\varphi(u_*)$ must be in the common neighbourhood of
    $\{\varphi'(w_i) : 1 \leq i \leq k\}$.
    More generally, for each $1 \leq i \leq k$, we define the set
    \begin{equation}
      \label{eq:APhiPrimeDef}
      A_{\varphi'}^{(i)} = A_{\varphi'}^{(i-1)}
                           \cap N_X\big( \varphi'(w_i) \big)
    \end{equation}
    of vertices available to embed $u_*$ if its only neighbours in $U'$ were
    $w_1,\ldots, w_i$.

    Now observe that, as every $\varphi' \in \Phi(U')$ embeds vertices
    $u \in U'$ in $V_{\psi(u)}$, our assumption (in \eqref{eq:homoSmall}) that
    $\psi$ assigns at most a $1 - \delta$ fraction of $V_{\psi(u)}$ to $\psi(u)$
    implies that
    \begin{equation}
      \label{eq:lowerBoundANaught}
      |A_{\varphi'}^{(0)}| \geq |V_{\psi(u_*)}|
                                - |V_{\psi(u_*)}
                                \cap \varphi'(U')|
                           \ge  \delta \big|V_{\psi(u_*)}\big|
                           =    \delta s.
    \end{equation}
    Suppose that $\varphi' \in \Phi(U')$ satisfies
    \begin{equation}
      \label{eq:goodEmbedding}
      |A_{\varphi'}^{(k)}| \geq \left( \frac{\delta}{2} \right)^{k} |A_{\varphi'}^{(0)}|.
    \end{equation}
    By \eqref{eq:lowerBoundANaught}, $k \leq \Delta$ and our choice of $\beta$
    in \eqref{eq:choiceOfEps}, we then have
    $$
      |A_{\varphi'}^{(k)}| \geq \left( \frac{\delta}{2} \right)^{\Delta}\delta s
                           \geq 4\beta s,
    $$
    so $\varphi'$ has at least $4 \beta s$ extensions to an embedding
    $\varphi : H[U] \to X$, as desired.

    To complete the proof, it then suffices to show that at most half of the
    embeddings in $\Phi(U')$ fail \eqref{eq:goodEmbedding}.
    For each $\varphi' \in \Phi(U')$ that fails \eqref{eq:goodEmbedding}, fix
    the smallest $i$ such that
    \[
      |A_{\varphi'}^{(i+1)}| < \frac{\delta \, |A_{\varphi'}^{(i)}|}{2}.
    \]
    By the minimality of $i$, we have
    \begin{equation}
      \label{eq:lowerBoundAJayMinusOne}
      |A_{\varphi'}^{(i)}| \geq \left( \frac{\delta}{2} \right)^\Delta \delta s
                           \geq \eps s.
    \end{equation}
    We will upper bound the number of $\varphi' \in \Phi(U')$ that fail
    \eqref{eq:goodEmbedding} by choosing $i$ and
    $\varphi'_i \in \Phi(U' \setminus \{w_{i+1}\})$, and counting the number
    of ways in which each $\varphi'_i$ can be extended to some $\varphi'$,
    that is, the number of $\varphi'$ with
    $\varphi'|_{U' \setminus \{w_{i+1}\}} = \varphi'_i$.

    Fix $0 \leq i \leq k - 1$ and
    $\varphi_i' \in \Phi(U' \setminus \{w_{i+1}\})$, and define
    \[
      B
      = B_i(\varphi_i')
      = \Bigg\{ \varphi'(w_{i+1})\, :\, \varphi' \in \Phi(U')\,,\ \varphi' \text{ extends $\varphi'_i$\,, and } |A_{\varphi'}^{(i+1)}| < \frac{\delta \, |A_{\varphi'}^{(i)}|}{2} \Bigg\}.
    \]
    We will show that $|B| \le \eps s$, and so at most $\eps s$ extensions
    $\varphi'$ of $\varphi'_i$ satisfy
    $|A_{\varphi'}^{(i+1)}| < \delta|A_{\varphi'}^{(i)}|/2$.
    Observe that $A_{\varphi'}^{(i)}$ is determined by $\varphi'_i$, since
    $\varphi'(w_{i+1}) \in V_{\psi(w_{i+1})}$ and
    $\psi(w_{i+1}) \neq \psi(u_*)$.
    If $\varphi'$ fails \eqref{eq:goodEmbedding} with smallest index $i$, then
    $|A_{\varphi'}^{(i)}| \ge \eps s$ by \eqref{eq:lowerBoundAJayMinusOne}, so
    we may assume that this holds for every extension $\varphi'$ of
    $\varphi'_i$.

    By definition of $A_{\varphi'}^{(i+1)}$, \eqref{eq:APhiPrimeDef},
    fewer than $\delta |A_{\varphi'}^{(i)}| / 2$ elements of
    $A_{\varphi'}^{(i)}$ are neighbours of $\varphi'(w_{i+1}) \in B$.
    We conclude that
    \begin{equation}
      \label{eq:BFailsDensity}
      \frac{e_X\big( B, A_{\varphi'}^{(i)} \big)}{|B| \, |A_{\varphi'}^{(i)}|} < \frac{\delta}{2}.
    \end{equation}
    The set $A_{\varphi'}^{(i)}$ is contained in $V_{\psi(u_*)}$ and has size
    at least $\eps s$ by assumption, and
    $B \subseteq V_{\psi(w_{i+1})}$.
    As the pair $(V_{\psi(w_{i+1})}, V_{\psi(u_*)})$ is $\eps$-regular and
    $\delta$-dense in $X$, and $\eps \le \delta/2$ by \eqref{eq:choiceOfEps},
    it follows that $|B| < \eps s$, as otherwise the left-hand side of
    \eqref{eq:BFailsDensity} would be at least $\delta - \eps \ge \delta/2$.

    To complete the counting, observe that
    $\varphi'_i \in \Phi(U' \setminus \{w_{i+1}\})$, since both properties that
    define
    $\Phi(\cdot)$ are preserved under restrictions, so the induction hypothesis
    \eqref{eq:inductionNew} applies.
    Combining it all, the number of $\varphi' \in \Phi(U')$ that fail
    \eqref{eq:goodEmbedding} is at most
    \begin{equation*}
      \sum_{i=0}^{k-1} \sigma(U' \setminus \{w_{i+1}\}) \, (\eps s)
      \le  \Delta \eps s \, (\beta s)^{-1} \sigma(U')
      \leq \frac{\sigma(U')}{2},
    \end{equation*}
    using that $|B| \le \eps s$, the induction
    hypothesis for $\sigma(\cdot)$ and our choice of $\eps = \beta^2/(16\Delta)$.
    This confirms that at most half of the $\varphi' \in \Phi(U')$ do not
    satisfy \eqref{eq:goodEmbedding}, and together with the fact that each
    $\varphi'$ satisfying \eqref{eq:goodEmbedding} has at least $4 \beta s$
    extensions, completes the proof of the
    \namecref{stmt:generalExtensionCount}.
  \end{claimproof}

  To complete the proof of \Cref{stmt:technicalEmbedding}, we need to show there
  are at least $\beta s \sigma(U')$ extensions that are also $\cY$-avoiding.
  We will therefore establish that there are at most $\beta s \sigma(U')$
  extensions of $\varphi' \in \Phi(U')$ to a \emph{bad} embedding
  $\varphi : H[U] \to X$, which we define as those $\varphi$ that embed $u_*$ in
  $V_{\psi(u_*)}$ but which are not $\cY$-avoiding.
  Combining this result with \eqref{eq:generalExtensionCount} will then complete
  the proof.

  First we claim that if $\varphi : H[U] \to X$ is bad, then we must have
  $\varphi(u_*) \in V(G_Y) \subset V(X)$ for some $Y \in \cY$, where, recall,
  the graph $G_Y$ has $V(G_Y) = \bigcup_{e \in Y} e$ and $E(G_Y) = Y$.
  As $\varphi'$ is $\cY$-avoiding, if there exists some $Y \in \cY$ such that
  $Y \subseteq E(H_U')$ for $H'_U = \varphi( H[U] )$, then in fact
  $$
    Y \cap \big( E(H_U') \setminus E(H'_{U'}) \big) \neq \emptyset
  $$
  for $H'_{U'} = \varphi'(H[U']) = \varphi(H[U'])$.
  But every edge in $E(H_U') \setminus E(H'_{U'})$ includes $\varphi(u_*)$ (recall that
  $U = U' \cup \{u_*\}$), so indeed $\varphi(u_*) \in V(G_Y)$.

  Our strategy to count the bad embeddings $\varphi : H[U] \to X$ is as follows.
  First for each fixed $Y \in \cY$ we will count embeddings
  $\varrho : H[W \cup \{u_*\}] \to X$, for some $W \subset U'$ satisfying
  $|W| = v(G_Y) - 1$ and
  \begin{equation*}
    Y \subset E(H_*),
  \end{equation*}
  where $H_* = \varrho(H[W \cup \{u_*\}])$.
  Thus, $W \cup \{u_*\}$, $\varrho$ and $Y$ witness the fact that $\varphi$
  fails to be $\cY$-avoiding.
  After that count, we will sum over the choices for $Y$ and use the induction
  hypothesis (specifically, \eqref{eq:restriction}), to count the extensions of
  each $\varrho_W := \varrho|_W$ to a $\varphi' \in \Phi(U')$.

  In order to bound the number of such $\varrho : H[W \cup \{u_*\}] \to X$, we
  will in fact show that, given $Y$ and $u_*$, we can specify $\varrho$ and $W$.
  To do so, we first choose $\varrho(u_*) = r_1 \in V(G_Y)$, with $y$ choices,
  and then fix an arbitrary spanning forest of $G_Y$ with roots
  $\{r_1, \ldots, r_\kappa\}$.
  For $u_2, \ldots, u_\kappa \in W$ satisfying $\varrho(u_i) = r_i$, there are
  at most $s^{\kappa-1}$ choices: we have $r_i \in V_{v_i}$ for some
  $v_i \in V(K)$, so $u_i \in \psi^{-1}(v_i)$ and \eqref{eq:homoSmall} yields
  at most $s$ choices for each $u_i$ with $2 \le i \le \kappa$.
  Finally, we number the options for the rest of $\varrho$ by traversing $H$ in
  breadth-first order\footnote{For some ordering of $V(H)$ fixed globally,
  beforehand.}, starting from $\{u_*, u_2, \ldots, u_{\kappa}\}$.
  That is, let $v' \in V(G_Y)$ be $v' = \varrho(u')$ for some
  $u' \in W \cup \{u_*\}$.
  For each $v \in N_{G_Y}(v')$, we pick $u \in N_H(u')$ to set $\varrho(u) = v$,
  for which there are $\Delta(H) \le \Delta$ possibilities.
  Thus, there are in total
  \begin{equation}
    \label{eq:UBEmbedFInH}
    y s^{\kappa-1} \Delta^{y-\kappa}
  \end{equation}
  embeddings $\varrho : H[W \cup \{u_*\}] \to X$ with the desired properties.

  For a given $Y \in \cY_{y, \kappa}$, we can now bound the number of bad
  $\varphi : H[U] \to X$ such that $Y \subset E(H'_U)$ for
  $H'_U = \varphi(H[U])$ by
  \begin{equation}
    \label{eq:UBExtensionOfZeta}
    \Big( y s^{\kappa-1}\Delta^{y-\kappa} \Big) \, \sigma(U' \setminus W) \le y s^{\kappa-1}\Delta^{y-\kappa} \, \left( (\beta s)^{1-y} \, \sigma(U') \right)
  \end{equation}
  by bounding the choices for $\varrho : H[W \cup \{u_*\}] \to X$ with
  \eqref{eq:UBEmbedFInH} then extending $\varrho$ to $\varphi' \in \Phi(U')$
  with $\sigma(U' \setminus W)$ choices, and finally using induction via
  \eqref{eq:restriction}.
  Combining \eqref{eq:UBExtensionOfZeta} with the assumption that
  $|\cY_{y,\kappa}| \leq (\eps s)^{y-\kappa+1}$,
  \Cref{stmt:technicalEmbedding}\ref{item:numberOfYWithVerticesAndComponents},
  we conclude that the number of bad $\varphi : H[U] \to X$ for some
  $Y \in \cY_{y, \kappa}$ is at most
  \begin{equation}
    \label{eq:badEmbeddingsForYAndKappa}
    (\eps s)^{y-\kappa+1} \left( y s^{\kappa-1}\Delta^{y-\kappa} \, (\beta s)^{1-y} \, \sigma(U') \right) \leq \eps s \, \sigma(U') \, y \left( \frac{\Delta \eps}{\beta^2} \right)^{y/2},
  \end{equation}
  by rearranging and using that $y \geq 2 \kappa$.
  The total number of bad embeddings $\varphi : H[U] \to X$ is then the sum of
  \eqref{eq:badEmbeddingsForYAndKappa} over all choices of $y \ge 2$ and
  $1 \le \kappa \le y / 2$, so we obtain
  \begin{equation*}
    \sum_{y \geq 2} \sum_{\kappa=1}^{y/2} \eps s \, \sigma(U') \, y \left( \frac{\Delta\eps}{\beta^2} \right)^{y/2}
    \leq \eps s \, \sigma(U') \sum_{y \geq 2} y^2 \left( \frac{\Delta\eps}{\beta^2} \right)^{y/2}
    \le  \beta s \, \sigma(U')
  \end{equation*}
  where the last inequality is a consequence of our choice of $\eps$ in
  \eqref{eq:choiceOfEps}:
  \[
    \eps \sum_{y \geq 2} y^2 \left( \frac{\Delta\eps}{\beta^2} \right)^{y/2}
    \leq \eps \sum_{y \geq 2} y^2 4^{-y}
    \leq \beta.
  \]

  The total number of bad embeddings is therefore at most $\beta s \sigma(U')$,
  which, combined with \eqref{eq:generalExtensionCount} in
  \Cref{stmt:generalExtensionCount}, completes the proof.
\end{proof}

\section{A container theorem for \texorpdfstring{$(n, \Delta)$}{(n, Delta)}-bounded graphs}
\label{sec:containers}

The goal of this section is to prove our main container result,
\Cref{stmt:containersForBddDegreeH}, which we restate below for convenience.

\containersForBddDegreeH*

As we have previously discussed, the proof of
\Cref{stmt:containersForBddDegreeH} combines the
\citeauthordash{campos2026+containers} container lemma,
\Cref{stmt:containersCoversLogDep} (restated below), with
\Cref{stmt:supsatFamily}, proved in the previous \namecref{sec:supsat}.

\containersCoversLogDep*

To connect the conclusion of
\Cref{stmt:containersCoversLogDep}\ref{item:smallCover} with the assumptions of
\Cref{stmt:supsatFamily}, we will rely on \Cref{stmt:supsatWeight}.
In its statement and in what follows, we say that a family
$\cY \subset 2^{E(K_N)}$ covers the copies of a graph $H$ in some $N$-vertex
graph $X$ if, for every copy $H'$ of $H$ in $X$, there exists a non-empty
set $Y \in \cY$ such that $Y \subset E(H')$.

\begin{lemma}
  \label{stmt:supsatWeight}
  For every $\Delta \ge 2$ and $\alpha > 0$, there exist $C \geq 1$ and
  $0 < \delta < 1/2$ such that the following holds for all $n \in \NN$ and
  $N \geq Cn$.
  Let $H$ be an $(n, \Delta)$-bounded graph with $H \subset F[n]$ for some graph
  $F$.
  For all $q \geq CN^{-1/m_2(H)}$, graphs $X$ on $N$ vertices and
  $\cY \subset 2^{E(K_N)}$, if $\cY$ covers the copies of $H$ in $X$ and
  satisfies
  \begin{equation}
    \label{eq:weightSmall}
    w_q(\cY) < \delta q N^2,
  \end{equation}
  then $X$ is $\alpha \tbinom{N}{2}$-close to $F$-free.
\end{lemma}

We first show how \Cref{stmt:containersForBddDegreeH} follows from
\Cref{stmt:containersCoversLogDep} and \Cref{stmt:supsatWeight}.

\begin{proof}[Proof of \Cref{stmt:containersForBddDegreeH} assuming \Cref{stmt:supsatWeight}]
  Fix $\Delta \in \NN$ and $\alpha > 0$, let $C \geq 1$ and $0 < \delta < 1/2$
  be given by \Cref{stmt:supsatWeight}.
  Let $C' \geq 1$ be sufficiently large in terms of $C$, $\Delta$ and $\delta$,
  and let $n,N \in \NN$ satisfy $N \geq C'n$.
  Further fix an $(n, \Delta)$-bounded graph $H \subset F[n]$.
  Define $\cH$ as the hypergraph encoding copies of $H$: its vertex set is
  $V(\cH) = E(K_N)$ and each of its edges corresponds to the edges in a copy of
  $H$ in $K_N$.
  Applying \Cref{stmt:containersCoversLogDep} to $\cH$ with
  \begin{equation}
    \label{eq:containerLemmaApplicationParameters}
    k =   e(H)
      \le \Delta n, \qquad v(\cH)
      =   \binom{N}{2}, \qquad \text{and} \qquad \delta
      >   q
      =   CN^{-1 / m_2(H)},
  \end{equation}
  we obtain a family $\cS$ and functions $f$ and $g$ satisfying
  items~\ref{item:smallFingerprint},
  \ref{item:fingerprintsInsideContainersContain} and \ref{item:smallCover}
  in its statement.
  Define
  \begin{equation}
    \label{eq:defCPrime}
    \cX' = \big\{ g(S) : S \in \cS \big\}
  \end{equation}
  and let $\cX$ be the collection of graphs $G_{X'}$ obtained from the edge sets
  $X' \in \cX'$, i.e., $V(G_{X'}) = \bigcup_{e \in X'} e$ and $E(G_{X'}) = X'$.
  As \Cref{stmt:containersForBddDegreeH}\ref{item:containersContain} follows
  directly from
  \Cref{stmt:containersCoversLogDep}\ref{item:fingerprintsInsideContainersContain}
  and the definition of $\cH$, we will complete the proof once we determine that
  $\cX$ satisfies \ref{eq:collectionSize} and
  \ref{item:containersAreCloseToFFree}.

  First, we prove that $\cX$ satisfies \ref{eq:collectionSize}.
  Observe that $|\cX| \le |\cX'| \le |\cS|$ by \eqref{eq:defCPrime} and our
  definition of $\cX$.
  We first substitute \eqref{eq:containerLemmaApplicationParameters} in the
  conclusion of \Cref{stmt:containersCoversLogDep}\ref{item:smallFingerprint},
  which implies that every $S \in \cS$ satisfies
  \[
    |S| \leq 2^8 q \delta^{-1} v(\cH) (\log v(\cH))(\log k)
        \leq 2^8 C \delta^{-1} N^{2-1/m_2(H)} (\log N)^2.
  \]
  Setting
  $$
    s = 2^8 C \delta^{-1} N^{2-1/m_2(H)} (\log N)^2,
  $$
  we then bound
  \begin{equation*}
    |\cX| \leq |\cS|
          \leq \sum_{i=0}^s \binom{\binom{N}{2}}{i}
          \leq \exp\Big( C' N^{2-1 / m_2(H)} (\log N)^3 \Big)\, ,
  \end{equation*}
  by choosing $C' \ge 2^9 C \delta^{-1}$, which, after relabelling $C'$ to $C$,
  establishes \Cref{stmt:containersForBddDegreeH}\ref{eq:collectionSize}.

  It remains only to establish
  \Cref{stmt:containersForBddDegreeH}\ref{item:containersAreCloseToFFree}, that
  every $X \in \cX$ is $\alpha \tbinom{N}{2}$-close to $F$-free.
  To do so, fix $X \in \cX$, let $X' = E(X) \in \cX'$ and let $\cY$ be the cover
  of $\cH[X']$ given by
  \Cref{stmt:containersCoversLogDep}\ref{item:smallCover}, which satisfies
  \[
    w_q(\cY) \le \delta q |X'| < \delta q N^2.
  \]
  Observe that, by the definition of $X$ from $X'$, we have that $\cY$ covers
  the copies of $H$ in $X$.
  We now apply \Cref{stmt:supsatWeight} with $\Delta$, $\alpha$ and $q$ to
  conclude that $X$ is $\alpha \tbinom{N}{2}$-close to $F$-free.
  This establishes
  \Cref{stmt:containersForBddDegreeH}\ref{item:containersAreCloseToFFree} and
  completes the proof.
\end{proof}

To finish this section, we present the proof of \Cref{stmt:supsatWeight}.
Recall that we also defined, for $\cY$, the family
\[
  \cY_{y, \kappa} = \Big\{ Y \in \cY : v(G_Y) = y \quad \text{and} \quad c(G_Y) = \kappa \Big\},
\]
where $G_Y$ denotes the graph on vertex set $\bigcup_{e \in Y} e$ and edge set
$Y$, and $c(G_Y)$ is the number of connected components of $G_Y$.
The proof will simply consist of relating $w_q(\cY)$ to the size of
$\cY_{y,\kappa}$ and then applying Lemma~\ref{stmt:supsatFamily}.

\begin{proof}[Proof of \Cref{stmt:supsatWeight}]
  Fix $\Delta \in \NN$ and $\alpha > 0$, let $C \geq 1$ be the constant given by
  \Cref{stmt:supsatFamily}, and set $\delta = 1/(2C^2)$.
  We may assume, without loss of generality, that $N = Cv(H) = Cn$ by padding
  $H$ with isolated vertices if necessary.
  Observe that we can also assume that $\cY \subset 2^{E(X)}$ and each
  $Y \in \cY$ is contained in some copy of $H$ in $X$.
  Indeed, if there is $Y \in \cY$ which is not contained in any copy of $H$ in
  $X$, we
  can remove $Y$ from $\cY$ and obtain a new family $\cY'$ with
  $w_q(\cY') < w_q(\cY)$.

  Our goal will be to establish that the conditions to apply
  \Cref{stmt:supsatFamily} hold for $H \subset F[n]$, $\cY$ and $X$, except $X$
  being $\alpha \tbinom{N}{2}$-far from $F$-free.
  As such an application of the \namecref{stmt:supsatFamily} would directly
  contradict the assumption that $\cY$ covers the copies of $H$ in $X$, we will
  conclude that $X$ is $\alpha \tbinom{N}{2}$-close to $F$-free.
  It is easy to check, reading the statement of \Cref{stmt:supsatFamily}, that
  it now suffices to prove that
  \begin{equation}
    \label{eq:boundInFfc}
    |\cY_{y,\kappa}| \leq n^{y-\kappa+1}
  \end{equation}
  holds for any $y,\kappa \in \NN$.

  Fix $y,\kappa \in \NN$ and observe that, since $\cY_{y,\kappa} \subset \cY$,
  it follows from \eqref{eq:weightSmall} that
  \begin{equation}
    \label{eq:weightFfc}
    w_q(\cY_{y,\kappa}) \leq w_q(\cY) < \delta q N^2 \leq qn^2,
  \end{equation}
  where the last inequality follows from $\delta \leq C^{-2}$ and $N = Cn$.
  Note that $\cY_{y, \kappa}$ is non-empty only when $2\kappa \leq y$, as the
  graph $G_Y$ defined by $Y \in \cY_{y,\kappa}$ does not have isolated vertices.
  Now let
  \[
    m = m(y,\kappa) = \max\Big\{ |Y| \, :\, Y \in \cY_{y,\kappa} \Big\}
  \]
  and observe that, as $q < 1$, we have
  \begin{equation*}
    w_q(\cY_{y,\kappa}) \geq |\cY_{y,\kappa}| \, q^{m}
  \end{equation*}
  which, combined with \eqref{eq:weightFfc}, implies that
  \begin{equation}
    \label{eq:upperBoundOnSizeOfFfc}
    |\cY_{y,\kappa}| \leq q^{1-m}n^2.
  \end{equation}
  Combining \eqref{eq:upperBoundOnSizeOfFfc} with \eqref{eq:boundInFfc}, we see
  that, to complete the proof, it suffices to establish that
  \[
    q^{1-m} n^2 \leq n^{y-\kappa+1},
  \]
  or, equivalently, that
  \begin{equation*}
    q^{m-1} \geq n^{-(y-\kappa-1)}
  \end{equation*}
  holds.
  By the definition of $m = m(y, \kappa)$, it is enough to show that, for every
  $Y \in \cY_{y,\kappa}$, we have
  \begin{equation}
    \label{eq:whatIsEnoughForEachF}
    q^{|Y|-1} \geq n^{-(y-\kappa-1)}.
  \end{equation}
  Thus, fix $Y \in \cY_{y,\kappa}$ and let $G_{Y_1}, \ldots, G_{Y_{\kappa}}$
  denote the connected components of $G_Y$.
  Further let $y_i = v(G_{Y_i})$ and $m_i = e(G_{Y_i})$ for each
  $i \in [\kappa]$, so that
  \[
    y =    \sum_{i=1}^\kappa y_i, \qquad |Y|
      =    \sum_{i=1}^\kappa m_i, \quad \text{and} \quad y_i - 1
      \leq m_i
  \]
  for all $i \in [\kappa]$.

  Expanding the definition of $m_2(H)$, \eqref{eq:m2Density}, in our assumption
  that $q \geq C N^{-1/m_2(H)}$, we obtain
  \begin{equation}
    \label{eq:m2expansionInQLowerBound}
    q^{e(H')-1} \geq C^{e(H')-1} N^{-(v(H')-2)}
  \end{equation}
  for every $H' \subset H$ satisfying $v(H') \ge 3$.
  Note that, when $v(H') = 2$, \eqref{eq:m2expansionInQLowerBound} also holds
  (trivially).
  Recall that we have assumed that each $G_{Y_i}$ is a subgraph of $H$, and
  therefore we can apply
  \eqref{eq:m2expansionInQLowerBound} with $H' = G_{Y_i}$ to conclude that
  \begin{equation}
    \label{eq:qInequalityForEachComponent}
    q^{m_i-1} \geq C^{m_i-1} N^{-(y_i-2)}
  \end{equation}
  for each $i \in [\kappa]$.
  Therefore, taking the product over all $i \in [\kappa]$ in
  \eqref{eq:qInequalityForEachComponent}, we obtain
  \begin{equation}
    \label{eq:lowerBoundOnQ}
    \prod_{i=1}^\kappa q^{m_i-1}
    \geq \prod_{i=1}^\kappa C^{m_i-1}N^{-(y_i-2)}
    =    C^{\sum_{i=1}^\kappa(m_i-1)}N^{-\sum_{i=1}^\kappa(y_i-2)}
    =    C^{|Y|-\kappa}N^{-(y-2\kappa)}.
  \end{equation}
  On the other hand, we also have
  \begin{equation}
    \label{eq:equalityForQ}
    \prod_{i=1}^\kappa q^{m_i-1} = q^{\sum_{i=1}^\kappa(m_i-1)} = q^{|Y|-\kappa}
  \end{equation}
  so combining \eqref{eq:equalityForQ} with \eqref{eq:lowerBoundOnQ} we have
  \[
    q^{|Y|-\kappa} \geq C^{|Y|-\kappa}N^{-(y-2\kappa)} \geq n^{-(y-2\kappa)},
  \]
  where in the last inequality we used $|Y| \geq y - \kappa$ and $N = Cn$.
  Multiplying both sides by $q^{\kappa-1}$ finally yields
  \[
    q^{|Y|-1} \geq q^{\kappa-1}n^{-(y-2\kappa)} \geq n^{-(y-\kappa-1)}
  \]
  where we used $qn \geq 1$ in the last inequality.
  This is exactly \eqref{eq:whatIsEnoughForEachF}, and, by the previous
  reasoning, the proof is complete.
\end{proof}

\section{The threshold for partition universality}
\label{sec:conlonConjecture}

Our goal in this section is to prove \Cref{stmt:universalColour}, which solves a
conjecture of \citeauthor{conlon2026combinatorial}.
We restate it below for convenience.

\UniversalColour*

The main idea for the improvement of this proof over \Cref{stmt:m2Universality}
is simple:
we first embed all copies of $K_{\Delta+1}$ in $H$, where $H$ is an
$(n, \Delta)$-bounded graph, using more classical tools, and then embed the rest
of the graph as we did in \Cref{sec:proofWithLog}.
Concretely, we know that $G(N,p)\rarrow K_{\Delta+1}$ with high probability
whenever
$p \geq CN^{-2/(\Delta+2)}$, by the random Ramsey
theorem~\cite{rodl1995threshold}.
On the other hand, $H$ with $\Delta(H) \le \Delta$ only attains
$m_2(H) = (\Delta + 2)/2$ if it contains a $K_{\Delta+1}$.
\Cref{stmt:m2DensityCliquefree} below, together with \Cref{stmt:m2Universality},
implies that $G(N,p)\rarrow H$ with
high probability for every $K_{\Delta+1}$-free $H$ with $\Delta(H) \le \Delta$
whenever $p \geq C N^{-2/(\Delta+2)} (\log N)^3$, and this lower bound on $p$
could even be reduced by a polynomial factor.

\begin{observation}
  \label{stmt:m2DensityCliquefree}
  Let $H$ be a graph.
  If $2 \leq \Delta(H) \le \Delta$ and $K_{\Delta+1} \not \subset H$, then
  $$
    m_2(H) \leq \frac{\Delta + 2}{2} - \frac{1}{\Delta'},
  $$
  where $\Delta' = \Delta$ for even $\Delta$ and $\Delta' = \Delta - 1$
  otherwise.
\end{observation}

Making this strategy precise is slightly technical.
We start in the same way as in the proof of \Cref{stmt:m2Universality}: if
$G \sim G(N, p)$ has a $t$-edge colouring without an $(n, \Delta)$-universal
colour, then there exist graphs $G_1, \ldots, G_t \subset K_N$ such that
\begin{equation}
  \label{eq:coveringGByGi}
  G = \bigcup_{i=1}^t G_i
\end{equation}
and each $G_i$ is not $(n,\Delta)$-universal, that is, there is an
$(n,\Delta)$-bounded graph $H_i \not \subset G_i$.

To handle each $G_i$, we prove the following
\namecref{stmt:universalityCommonBeginning}, according to which one of two
cases must hold.
In the first, $G_i$ avoids some $(n, \Delta)$-bounded graph that is
$K_{\Delta+1}$-free, which has $2$-density at most
$(\Delta + 2)/2 - 1/\Delta'$ by \Cref{stmt:m2DensityCliquefree}, so we obtain a
polynomial improvement over the proof in \Cref{sec:proofWithLog}.
In the second, there is a large set $U_i \subset V(G_i)$ such that
$G_i[U_i]$ is $K_{\Delta+1}$-free.
Since we reuse the \namecref{stmt:universalityCommonBeginning} in
\Cref{sec:improvedSizeRamsey}, we state it in greater generality than needed
here.
In this section, we take $\cK = \{K_{\Delta+1}\}$.
\begin{lemma}
  \label{stmt:universalityCommonBeginning}
  Let $n, d, k, N \in \NN$ satisfying $k,d \geq 2$, and let $\cK$ be a
  collection of $d$-regular graphs on at most $k + 1$ vertices.
  If $G$ is an $N$-vertex graph that is not $(n, d)$-universal, then either
  there exists
  \begin{enumerate}[(i)]
    \item an $(n, d)$-bounded graph $H'$ that is $\cK$-free and satisfies
          $H' \not \subset G$, or\label{item:ndBounded}
          \smallskip
    \item a set $U \subset V(G)$ with $|U| \ge N - n$ and
          $K_{k+1} \not \subset G[U]$.\label{item:FFree}
  \end{enumerate}
\end{lemma}

\begin{proof}
  Let $H \not \subset G$ be an $(n, d)$-bounded graph, and decompose
  $H = H' \cup Q$ where $H'$ is a $\cK$-free graph, $Q$ is a (potentially
  empty) union of copies of graphs in $\cK$, and $H'$ and $Q$ are vertex disjoint.
  As $H' \subset H$ and $H'$ is $\cK$-free, the proof is complete
  if\footnote{In case $\Delta(H') < d$, $K \subset Q$ for some $K \in \cK$.
  Since $K$ is $d$-regular, this implies that $v(H') \leq n - d - 1$, so
  we can add a $K_{1,d}$ to $H'$ in $d + 1$ additional vertices
  to ensure that the resulting graph is $(n,d)$-bounded.}
  $H' \not \subset G$.

  We can now assume that $G$ has a copy of $H'$ located in some vertex subset
  $W_1 \subset V(G) =: V$.
  Let $Q' \subset Q$ be a maximal collection of vertex-disjoint graphs in $\cK$
  such that there exists a copy of $Q'$ in $G[V \setminus W_1]$.
  Let $W_2 \subset V \setminus W_1$ be its vertex-set, so that
  $Q' \subset G[W_2]$.
  It follows from $H' \subset G$ that $Q' \subsetneq Q$, otherwise we would
  contradict $H \not \subset G$.
  Therefore, letting $U = V \setminus (W_1 \cup W_2)$, by the maximality of
  $Q'$, we conclude that $K \not \subset G[U]$ for some $K \in \cK$.
  By assumption, $v(K) \leq k + 1$, and therefore $K_{k+1} \not \subset G[U]$.
  Since $|U| = |V| - (|W_1| + |W_2|) \geq N - n$ this completes the proof.
\end{proof}

We combine \Cref{stmt:universalityCommonBeginning} with
\Cref{stmt:m2DensityCliquefree} to obtain \Cref{stmt:decomposition} below.
To state it, it will be convenient to define the graph collections
\[
  \cG_{n, d, \theta}(N) = \Big\{ G \subset K_N : G \text{ is $H'$-free for some $(n, d)$-bounded graph $H'$ with $m_2(H')\leq \theta$} \Big\}
\]
and
\[
  \cT_{n, \ell}(N) = \Big\{ G \subset K_N : G[U] \text{ is $K_{\ell+1}$-free for some } U \subset V(K_N) \text{ with } |U| \ge N - n \Big\}.
\]

\begin{lemma}
  \label{stmt:decomposition}
  Let $t, n, \Delta, N \in \NN$ with $\Delta \geq 2$ and
  \begin{equation*}
    \theta = \frac{\Delta + 2}{2} - \frac{1}{\Delta'} \,.
  \end{equation*}
  If $G$ is an $N$-vertex graph and there exist graphs $G_1, \ldots, G_t$ such
  that
  \[
    G = \bigcup_{i=1}^t G_i
  \]
  and each $G_i$ is not $(n, \Delta)$-universal, then
  $G_1, \ldots, G_t \in \cG_{n, \Delta, \theta}(N) \cup \cT_{n, \Delta}(N)$.
\end{lemma}

\begin{proof}
  Apply \Cref{stmt:universalityCommonBeginning} with
  $\cK = \big\{ K_{\Delta+1} \big\}$ for each $G_i$.
  When $G_i$ is $H'$-free for some $K_{\Delta+1}$-free $H'$, we have that
  $G_i \in \cG_{n, \Delta, \theta}(N)$ by \Cref{stmt:m2DensityCliquefree}.
  Otherwise $G_i$ satisfies
  \Cref{stmt:universalityCommonBeginning}\ref{item:FFree}, and we have that
  $G_i \in \cT_{n, \Delta}(N)$.
\end{proof}

We can now proceed as in the proof of \Cref{stmt:m2Universality} and find a
container for each $G_i$ in~\eqref{eq:coveringGByGi}.
\Cref{stmt:decomposition} allows us to treat the cases
$G_i \in \cG_{n, \Delta, \theta}(N)$ and $G_i \in \cT_{n, \Delta}(N)$
separately, and we first discuss the former.
By \Cref{stmt:containersForBddDegreeH}, each such $G_i$ is contained in a
container that is $\alpha \tbinom{N}{2}$-close to $K_{\Delta+1}$-free, for
small $\alpha > 0$.
Indeed, $G_i$ avoids some $(n, \Delta)$-bounded graph $H_i$ with
$m_2(H_i) \leq \theta$, so we may apply the
\namecref{stmt:containersForBddDegreeH} with $H_i$ and\footnote{By
$\chi(H_i) \le \Delta(H_i) + 1$, we have $H_i \subset K_{\Delta+1}[n]$.}
$F = K_{\Delta+1}$.
Since the specific $H_i$ depends on the graph $G_i$, in the proof of
\Cref{stmt:universalColour} we combine the container families for each
$(n, \Delta)$-bounded graph $H'$ with $m_2(H') \leq \theta$ into the single
family~\eqref{eq:unionOfContainersClique}.

It remains to handle the $G_i \in \cT_{n,\Delta}(N)$.
In this case, $G_i[U_i]$ is $K_{\Delta+1}$-free for some $U_i \subset V(G_i)$
with $|U_i| \geq N - n$, so we use the following container theorem for
$K_{\Delta+1}$-free graphs, whose proof is standard -- for instance, one can
deduce it from the graph removal lemma and~\cite[Theorem~D]{campos2026towards}
for the hypergraph encoding copies of $K_{\Delta+1}$ in $K_N$.

\begin{theorem}
  \label{stmt:containersForCliques}
  For every $\Delta \ge 2$ and every $\alpha > 0$, there exists $C > 0$ such
  that the following holds.
  For all sufficiently large $N \in \NN$, there exist a collection $\cS$ of
  $N$-vertex graphs and, for each $S \in \cS$, an $N$-vertex graph $Y_S$ such
  that the following holds.
  \begin{enumerate}[(i)]
    \item Every graph $S \in \cS$ satisfies
          $e(S) \leq CN^{2-2/(\Delta+2)}$.\label{item:fingerprintSizeClique}
    \item For all $N$-vertex $K_{\Delta+1}$-free graphs $G$, there exists
          $S \in \cS$ such that $S \subset G \subset Y_S$.
          \label{item:containersContainClique}
    \item Each $Y_S$ with $S \in \cS$ is $\alpha \binom{N}{2}$-close
          to $K_{\Delta+1}$-free.
          \label{item:containersAreCloseToKdFree}
  \end{enumerate}
\end{theorem}

We are now ready to prove \Cref{stmt:universalColour}.

\begin{proof}[Proof of \Cref{stmt:universalColour}]
  Let $c > 0$ be a sufficiently small constant chosen later in the proof
  depending on $t$ and $\Delta$, and let $0 < \alpha = \alpha(\Delta, t) < 2c$.
  Let $C \geq 1$ be a constant bigger than both of the constants given by
  applications of
  \Cref{stmt:containersForBddDegreeH} and \Cref{stmt:containersForCliques}
  with $\Delta$ and $\alpha$.
  Further let $\theta = (\Delta + 2)/2 - 1/\Delta'$ and $N \geq C'n$ for some
  sufficiently large constant $C' \geq C$.
  Define $\cE$ to be the collection of $N$-vertex graphs $G$ for which there are
  $G_1, \ldots, G_t \subset K_N$ such that
  \[
    G = \bigcup_{i=1}^t G_i
  \]
  and each $G_i$ is not $(n,\Delta)$-universal, that is, there is an
  $(n,\Delta)$-bounded graph $H_i \not \subset G_i$.
  By interpreting the graphs $G_1, \ldots, G_t$ as colour classes of a
  $t$-colouring of the edges of $G$, it suffices to show that
  \begin{equation*}
    \PP\big( G(N, p) \in \cE \big) = o(1)
  \end{equation*}
  for $p \geq C' N^{-2/(\Delta+2)}$.

  Applying \Cref{stmt:decomposition} to each $G \in \cE$ implies there must
  exist
  $G_1, \ldots, G_t \in \cG_{n, \Delta, \theta}(N) \cup \cT_{n, \Delta}(N)$ such
  that
  \begin{equation*}
    G = \bigcup_{i=1}^t G_i,
  \end{equation*}
  which in turn implies that
  \begin{equation}
    \label{eq:coveringGByDecompositionInColoursClique}
    \PP\big( G(N, p) \in \cE \big) \le \PP\!\left( \exists G_1, \ldots, G_t \in \cG_{n, \Delta, \theta}(N) \cup \cT_{n, \Delta}(N) : G(N, p) = \bigcup_{i=1}^t G_i \right).
  \end{equation}

  We apply \Cref{stmt:containersForBddDegreeH} with $\Delta$, $\alpha$ and
  $F = K_{\Delta+1}$ to obtain, for each $(n, \Delta)$-bounded $H'$ satisfying
  $m_2(H') \leq \theta$, a collection $\cX_{H'}$ satisfying items
  \ref{eq:collectionSize}, \ref{item:containersContain} and
  \ref{item:containersAreCloseToFFree} in that statement.
  Let
  \begin{equation}
    \label{eq:unionOfContainersClique}
    \cX = \bigcup_{H'} \cX_{H'}
  \end{equation}
  where the union ranges over all $(n, \Delta)$-bounded graphs ${H'}$ satisfying
  $m_2(H') \leq \theta$.
  On the other hand, we apply \Cref{stmt:containersForCliques} with $\Delta$
  and $\alpha$ to obtain a family $\cS$ satisfying
  items~\ref{item:fingerprintSizeClique}, \ref{item:containersContainClique}
  and~\ref{item:containersAreCloseToKdFree}.
  Below, we show how to use these container families to bound the right-hand
  side of \eqref{eq:coveringGByDecompositionInColoursClique}.

  Let $G_i \in \cG_{n,\Delta, \theta}(N) \cup \cT_{n,\Delta}(N)$ as in the
  right-hand side of \eqref{eq:coveringGByDecompositionInColoursClique}.
  Define $I \subset [t]$ as the indices $i \in [t]$ such that
  $G_i \in \cT_{n,\Delta}(N)$, so that $i \in [t] \setminus I$ implies
  $G_i \in \cG_{n,\Delta, \theta}(N) \setminus \cT_{n,\Delta}(N)$.
  Observe that, by definition, for each $i \in I$, there exists
  $U_i \subset V(G)$ satisfying $|U_i| \geq N - n$ and that $G_i[U_i]$ is
  $K_{\Delta+1}$-free.
  The set $U := \bigcap_{i \in I}U_i$ then satisfies $|U| \geq N - tn$ and,
  for every $i \in I$, $G_i[U]$ is $K_{\Delta+1}$-free.
  Therefore, for each $i \in I$, applying
  \Cref{stmt:containersForCliques}\ref{item:containersContainClique} to
  $G_i[U]$ yields $S_i \in \cS$ such that
  $S_i \subset G_i[U] \subset Y_{S_i}$, and we define
  \[
    Z_i = Y_{S_i} \quad \text{and} \quad X_i = \emptyset.
  \]
  On the other hand, for each $i \in [t] \setminus I$ we have
  $G_i \in \cG_{n,\Delta, \theta}(N)$ and, hence, by
  \Cref{stmt:containersForBddDegreeH}\ref{item:containersContain}, there exists
  $X_i \in \cX$ satisfying $G_i \subset X_i$, and we define
  \[
    Z_i = X_i \quad \text{and} \quad S_i = \emptyset.
  \]
  Therefore, in both cases, that is, for each $i \in [t]$, it holds that
  $S_i \subset G_i[U] \subset Z_i$ and, hence, when $G = \bigcup_{i=1}^tG_i$, we
  have that $G$ is in the event
  \[
    \cA\, = \, \Bigg\{ \, \bigcup_{i=1}^t S_i \subset G[U] \subset \bigcup_{i=1}^t Z_i\, \Bigg\}\,
  \]
  for some choice of $Z_i$, $S_i$, $X_i$ and $U$ as defined above.
  However, for each $i \in [t]$, $Z_i$ is determined either by $S_i \in \cS$
  (when $X_i = \emptyset$) or by $X_i \in \cX$.
  So, defining
  \[
    \cU = \Big\{ U \subset V(G) :|U| \geq N - tn \Big\},
  \]
  the event $\cA$ above is determined by $S_i \in \cS \cup \{\emptyset\}$,
  $X_i \in \cX \cup \{\emptyset\}$ for each $i \in [t]$ and some subset
  $U \in \cU$.
  Finally, taking $G \sim G(N,p)$, we can bound the right-hand side of
  \eqref{eq:coveringGByDecompositionInColoursClique} by
  \begin{equation}
    \label{eq:boundByAllContainers}
    \sum_{U \in \cU}\PP \bigg( \exists S_1,\ldots, S_t \in \cS \cup \{\emptyset\}\, , \exists X_1, \ldots, X_t \in \cX \cup \{\emptyset\} \,:\, G \in \cA \bigg).
  \end{equation}

  \Cref{stmt:containersForBddDegreeH}\ref{item:containersAreCloseToFFree} and
  \Cref{stmt:containersForCliques}\ref{item:containersAreCloseToKdFree}
  together imply that each $X_i$ and $Y_{S_i}$ is $\alpha \tbinom{N}{2}$-close
  to $K_{\Delta+1}$-free and, hence, $Z_i$ is $\alpha \tbinom{N}{2}$-close to
  $K_{\Delta+1}$-free.
  Fix a choice of $X_1, \ldots,X_t \in \cX \cup \{\emptyset\}$ and
  $S_1, \ldots, S_t \in \cS \cup \{\emptyset\}$, determining therefore $Z_i$ for
  each $i \in [t]$.
  By applying \Cref{stmt:ramseyAndTuranSupsat} to the graphs $Z_1, \ldots,Z_t$
  that are $\alpha \binom{N}{2}$-close to $K_{\Delta+1}$-free and
  \begin{equation}
    \label{eq:defX}
    X = \bigcup_{i=1}^t Z_i,
  \end{equation}
  we conclude that
  \begin{equation*}
    e(X) \leq \Bigg( 1 - \frac{1}{R_{t}(\Delta + 1)} + \alpha t \Bigg) \binom{N}{2}.
  \end{equation*}
  For $c = \big( 4t R_{t}(\Delta + 1) \big)^{-1} > 0$, and recalling that we
  chose $\alpha < 2c$, we obtain
  \[
    e(X) \leq (1 - 2c)\binom{N}{2}.
  \]
  Moreover, since $N \geq C'n \geq 2tn/c$ holds by taking $C'$ sufficiently
  large, we have $|U| \geq N - tn \geq (1 - c/2)N$ for every $U \in \cU$, thus
  \begin{equation}
    \label{eq:boundEdgesContainer}
    e(X) \leq (1 - c)\binom{|U|}{2}.
  \end{equation}
  We therefore conclude from \eqref{eq:boundEdgesContainer} that, for every
  $U \in \cU$, the bound
  \begin{equation}
    \label{eq:probForUB}
    \PP\big( G[U] \subset X \big) \leq \big( 1 - p \big)^{\binom{|U|}{2}-e(X)}
                                  \leq \exp\!\Bigg( -cp\binom{|U|}{2} \Bigg)
                                  \leq \exp\!\Big( -c p N^2/4 \Big)
  \end{equation}
  holds for every $X$ as \eqref{eq:defX} regardless of the choice of
  $X_1, \ldots,X_t \in \cX \cup \{\emptyset\}$ and
  $S_1, \ldots, S_t \in \cS \cup \{\emptyset\}$.
  Moreover, for any such choice, observe that $S_i \subset Z_i$ for every
  $i \in [t]$, and therefore, defining $S = S_1 \cup \cdots \cup S_t$ and
  recalling $X = Z_1 \cup \cdots \cup Z_t$, we have $S \subset X$.
  Now, noting that the events $\{S \subset G[U]\}$ and $\{G[U] \subset X\}$ are
  independent, we can use \eqref{eq:probForUB} to bound
  \begin{equation}
    \label{eq:probForUbWithFp}
    \PP\big( S \subset G[U] \subset X \big) \le p^{|S|} \exp\!\Big( -c p N^2/4 \Big).
  \end{equation}

  With \eqref{eq:probForUbWithFp}, we can take a union bound over all
  $X_1, \ldots, X_t \in \cX \cup \{\emptyset\}$, and then take another union
  bound over the $S = S_1 \cup \cdots \cup S_t$ with exactly $s$ edges, to
  obtain from \eqref{eq:boundByAllContainers} that
  \begin{equation}
    \label{eq:secondToLastBoundOnGInCalE}
    \PP\big( G(N, p) \in \cE \big) \leq 2^N \, (2|\cX|)^t \sum_{s=0}^{m} 2^{ts}\binom{\binom{N}{2}}{s} p^s \exp\!\Big( - cpN^2 / 4 \Big)
  \end{equation}
  where $m = CtN^{2-2/(\Delta+2)}$ is the maximum size of
  $S = S_1 \cup \cdots \cup S_t$ given by
  \Cref{stmt:containersForCliques}\ref{item:fingerprintSizeClique}.
  Observe that, by \Cref{stmt:containersForBddDegreeH}\ref{eq:collectionSize},
  we have
  \begin{equation}
    \label{eq:finalContainerFamilySizeClique}
    |\cX| \le  \sum_H \big|\cX_H\big|
          \le  n^{\Delta n} \exp\!\Big( C N^{2-1 / \theta} (\log N)^3 \Big)
          \leq \exp\!\Big( 2C N^{2-1 / \theta} (\log N)^3 \Big),
  \end{equation}
  since there are at most $n^{\Delta n}$ graphs $H$ which are
  $(n,\Delta)$-bounded and $C$ is larger than the constant given by
  \Cref{stmt:containersForBddDegreeH}.
  It now follows from \eqref{eq:probForUbWithFp},
  \eqref{eq:secondToLastBoundOnGInCalE} and
  \eqref{eq:finalContainerFamilySizeClique} that
  \begin{equation}
    \label{eq:boundInProbAfterUB}
    \PP\big( G(N, p) \in \cE \big) \leq \exp\!\Big( 3 C t N^{2-1 / \theta} (\log N)^3 \Big) \sum_{s=0}^{m} 2^{t s}\binom{\binom{N}{2}}{s} p^s \exp\!\Big( -cpN^2/4 \Big).
  \end{equation}
  Finally, observe that, by our choice of $p \geq C' N^{-2/(\Delta+2)}$ for some
  sufficiently large $C'$, we have that
  $m = C t N^{2-2/(\Delta+2)} \leq \beta p N^2$ for
  some constant $\beta > 0$ much smaller than $c > 0$, which yields
  \begin{equation*}
    \sum_{s=0}^{m} 2^{ts}\binom{\binom{N}{2}}{s} p^s
    \leq 2\sum_{s=1}^{m} \Bigg( \frac{2^{t+1}N^2p}{s} \Bigg)^s
    \leq \exp\Big( cpN^2/8 \Big).
  \end{equation*}
  Substituting the above in the right-hand side of
  \eqref{eq:boundInProbAfterUB} yields
  \begin{equation*}
    \PP\big( G(N, p) \in \cE \big)
    \leq \exp\!\Big( 3 C t N^{2-1 / \theta} (\log N)^3 - cpN^2/8 \Big)
    \le  \exp\!\Big( c N^{2-2 / (\Delta+2)} / 16 - c p N^2 / 8 \Big)
    =    o(1),
  \end{equation*}
  where the second inequality follows from $\theta < (\Delta + 2)/2$ and the
  fact that $C'$ (and therefore $N \geq C'n$) is sufficiently large, and the
  last equality follows from $p \geq C'N^{-2/(\Delta+2)}$.
  The proof is done by relabelling $C'$ to $C$.
\end{proof}

\section{Size-Ramsey numbers of bounded-degree graphs}
\label{sec:improvedSizeRamsey}

In this \namecref{sec:improvedSizeRamsey} we prove \Cref{stmt:sizeRamsey},
restated below.

\SizeRamsey*

As we have previously mentioned, we cannot prove this result using the
binomial random graph $G(N, p)$.
Instead of percolating the edges of $K_N$, then, we percolate cliques, as done
by \citet[Definition~5.2]{draganic2025size} in the work that established the
currently best known bounds for $\Delta = 3$.
Such a model is well-defined as a corollary of a classical result of
\citet{wilson1972existence,wilson1972existenceII,wilson1975existence} on the
existence of Steiner systems.

\begin{lemma}[\cite{wilson1972existence,wilson1972existenceII,wilson1975existence},
  see also {\cite[Corollary 5.1]{draganic2025size}}]
  \label{stmt:WilsonDec}
  For any $k \in \NN$, and large enough $N \in \NN$, with $N - 1$ divisible by
  $k(k - 1)$, there exists a partition of the edges of $K_N$ into cliques of
  size $k$.
\end{lemma}

\begin{definition}
  \label{def:GCnp}
  Fix any decomposition given by \Cref{stmt:WilsonDec},
  $K_N = Q_1 \cup \cdots \cup Q_m$.
  Let $G^k(N,p)$ be the random graph on $N$ vertices obtained by keeping each
  $Q_i$ independently with probability $p$.
\end{definition}

The motivation behind using this model is that it still globally looks like a
binomial random
graph with density (roughly) $p$, but locally it contains cliques that are much
larger than those in
$G(N,p)$.
In particular, both have $p\binom{N}{2}$ edges in expectation, but if
$p \leq c N^{-2/(\Delta+2)}$, then with high probability
$G(N,p)\nrarrow K_{\Delta+1}$ by the random Ramsey
theorem~\cite{rodl1995threshold}, whereas $G^k(N,p)\rarrow K_{\Delta+1}$ for
$k \geq R_t(\Delta + 1)$, as it keeps at least one clique $Q_i$ with high
probability.

Although \citeauthor{draganic2025size} also use this random graph, their final
host graph is a more elaborate construction, as they need to separately embed a
part of $H$ with bounded treewidth.
We avoid this completely by using only $G^k(N,p)$, which not only simplifies the
proof but also allows us to
extend their main result to any fixed number of colours $t \geq 2$.

Our strategy follows \Cref{sec:conlonConjecture}: we split $H$ into a sparser
graph $H'$, embedded using \Cref{stmt:containersForBddDegreeH}, and
vertex-disjoint dense pieces, embedded separately.
There, the dense pieces were copies of $K_{\Delta+1}$, which forced
$p \geq CN^{-2/(\Delta+2)}$.
In $G^k(N,p)$, the cliques $Q_i$ take care of the dense pieces at a much lower
density, so we can remove all $\Delta$-regular graphs on at most $\Delta + 2$
vertices.
Specifically, we can remove the graphs in
\begin{equation}
  \label{eq:defOfCK}
  \cK_\Delta
  = \begin{cases}
      \big\{ K_{\Delta+1},\, K_{\Delta+2} \setminus M_{\Delta+2} \big\}, & \text{if } \Delta \text{ is even}, \\
      \{K_{\Delta+1}\},                                                  & \text{if } \Delta \text{ is odd},
    \end{cases}
\end{equation}
where $M_{\Delta+2}$ is a perfect matching in $K_{\Delta+2}$.
The following analogue of \Cref{stmt:m2DensityCliquefree} bounds the 2-density
of what remains.

\begin{observation}
  \label{obs:m2Density}
  If $H$ has $3 \leq \Delta(H) \le \Delta$ and is $\cK_\Delta$-free then
  $$
    m_2(H) \leq \frac{\Delta + 2}{2} - \frac{1}{\Delta - 1}
           =    \frac{\Delta^2 + \Delta - 4}{2(\Delta - 1)}\,.
  $$
\end{observation}
Recall the definitions of the graph collections
\[
  \cG_{n, d, \theta}(N) = \Big\{ G \subset K_N : G \text{ is $H'$-free for some $(n, d)$-bounded graph $H'$ with $m_2(H')\leq \theta$} \Big\}
\]
and
\[
  \cT_{n, \ell}(N) = \Big\{ G \subset K_N : G[U] \text{ is $K_{\ell+1}$-free for some } U \subset V(K_N) \text{ with } |U| \ge N - n \Big\}.
\]
Similarly to the previous \namecref{sec:conlonConjecture}, where we had
\Cref{stmt:decomposition}, the following
\namecref{stmt:decompositionSizeRamsey} follows as a consequence of
\Cref{obs:m2Density} and \Cref{stmt:universalityCommonBeginning} applied to
$k = \Delta + 1$ and $\cK = \cK_\Delta$ defined in \eqref{eq:defOfCK}.

\begin{lemma}
  \label{stmt:decompositionSizeRamsey}
  Let $t, n, N \ge 2$ and $\Delta \ge 3$ be integers and
  \begin{equation*}
    \theta = \frac{\Delta^2 + \Delta - 4}{2(\Delta - 1)}.
  \end{equation*}
  If $G$ is an $N$-vertex graph and there exist graphs $G_1, \ldots, G_t$ on $N$
  vertices such that
  \[
    G = \bigcup_{i=1}^t G_i
  \]
  and each $G_i$ is not $(n, \Delta)$-universal, then
  $G_1, \ldots, G_t \in \cG_{n, \Delta, \theta}(N) \cup \cT_{n, \Delta+1}(N)$.
\end{lemma}

By \Cref{stmt:decompositionSizeRamsey}, each colour class that is not
$(n,\Delta)$-universal either avoids some $(n,\Delta)$-bounded $H'$ with
$m_2(H') \leq \theta$, which we handle with containers, or is
$K_{\Delta+2}$-free on a set $U$ of at least $N - n$ vertices.
To handle the latter, we need $G[U]$ to contain many edge-disjoint
cliques, each large enough to force a monochromatic $K_{\Delta+2}$.
This is the motivation for \Cref{stmt:disjointCliques}.

\begin{lemma}
  \label{stmt:disjointCliques}
  Let $N \in \NN$, $k \ge 12$ and $p > 0$.
  For all $U \subseteq V(G)$ with $|U| \geq N/2$, we have
  \begin{equation}
    \label{eq:probDisjointCliques}
    \PP\left( G[U]\text{ contains at most }\frac{pN^2}{4k^2}\text{ edge-disjoint copies of }K_{k/8} \right) \leq \exp\!\left( -\frac{pN^2}{16 k^2} \right)
  \end{equation}
  where $G \sim G^k(N,p)$.
\end{lemma}

\begin{proof}
  Let
  \[
    K_N = Q_1 \cup \cdots \cup Q_m \qquad \text{and} \qquad m
        = \frac{N(N - 1)}{k(k - 1)}
  \]
  be the decomposition in \Cref{def:GCnp} and define the set of indices
  \[
    I = \big\{ i \in [m]\, :\, |V(Q_i) \cap U| \geq k/8 \big\}.
  \]
  Observe that, for each $i \in [m] \setminus I$, we have
  $|V(Q_i) \cap U^c| \geq 7k/8$, and, hence
  \begin{equation}
    \label{eq:choose2LowerBound}
    \binom{|V(Q_i) \cap U^c|}{2} \geq \frac{1}{2}\,\frac{7k}{8}\,\bigg( \frac{7k}{8} - 1 \bigg)
                                 \geq \frac{k^2}{4}
  \end{equation}
  as $k \ge 12$.
  Further note that each edge of $G$ is covered by exactly one of the cliques
  $Q_i$, so
  \begin{equation}
    \label{eq:choose2Decomp}
    \sum_{i \in [m] \setminus I}\binom{|V(Q_i) \cap U^c|}{2}
    \leq \sum_{i \in [m]}\binom{|V(Q_i) \cap U^c|}{2}
    =    \binom{|U^c|}{2}
    \leq \frac{N^2}{8},
  \end{equation}
  where in the last inequality we used that $|U^c| \leq N/2$.
  Combining \eqref{eq:choose2LowerBound} and \eqref{eq:choose2Decomp}, we
  obtain
  \[
    \big( m - |I| \big)\,\frac{k^2}{4} \leq \frac{N^2}{8},
  \]
  which implies that
  \begin{equation}
    \label{eq:sizeOfI}
    |I| \geq \frac{m}{2} \geq \frac{N^2}{2k^2}.
  \end{equation}

  Finally, define the random variable $Z$ as the number of $i \in I$ such that
  $Q_i \subset G$.
  By \Cref{def:GCnp}, we have that $\PP\big( Q_i \subset G \big) = p$ and the
  events $\big\{ Q_i \subset G \big\}$ are independent for each $i \in [m]$.
  Therefore, $Z \sim \mathrm{Bin}\big( |I|,p \big)$ and, by
  \eqref{eq:sizeOfI}, $\EE Z = p|I| \geq pN^2/(2k^2)$.
  Chernoff's inequality then gives that the probability in
  \eqref{eq:probDisjointCliques} is at most
  \[
    \PP\bigg( Z \leq \frac{pN^2}{4k^2} \bigg) \leq \exp\!\bigg( - \frac{p N^2}{16 k^2} \bigg)
  \]
  as we wanted to show.
\end{proof}

We can now prove \Cref{stmt:sizeRamsey}.

\begin{proof}[Proof of \Cref{stmt:sizeRamsey}]
  Let $\alpha = \alpha(\Delta, t) > 0$ to be defined later, and let $C > 0$ be
  given by an application of \Cref{stmt:containersForBddDegreeH} with $\Delta$
  and $\alpha$.
  Further let $\theta = (\Delta^2 + \Delta - 4) / \big( 2(\Delta - 1) \big)$ and
  $C' \geq C$ be a sufficiently large integer.
  Our goal is to prove that, for $N = C'k(k - 1)n + 1$, the graph
  $G \sim G^k(N, p)$ with
  $k = k(\Delta, t) \in \NN$ and $p = C' N^{-1/\theta}(\log N)^3$ has
  \begin{equation}
    \label{eq:GArrowsH}
    G \rarrow H
  \end{equation}
  with high probability.
  As $e(G) \le 2 k p N^2$ with high probability, the choice of
  $N = C'k(k - 1)n + 1$ establishes
  \eqref{eq:sizeRamseyBound}.

  Observe that applying \Cref{stmt:decompositionSizeRamsey} to any $G$
  for which \eqref{eq:GArrowsH} fails, we conclude that there must exist
  $G_1, \ldots, G_t \in \cG_{n, \Delta, \theta}(N) \cup \cT_{n, \Delta+1}(N)$
  such that
  \begin{equation*}
    G \subset \bigcup_{i=1}^t G_i.
  \end{equation*}
  In terms of the probability of interest, then
  \begin{equation*}
    \PP\Big( G \nrarrow H \Big) \le \PP\!\left( \exists G_1, \ldots, G_t \in \cG_{n, \Delta, \theta}(N) \cup \cT_{n, \Delta+1}(N) : G \subset \bigcup_{i=1}^t G_i \right)
  \end{equation*}
  where here and throughout, $G \sim G^k(N, p)$.

  Applying \Cref{stmt:containersForBddDegreeH} with $\Delta$, $\alpha$ and
  $F = K_{\Delta+2}$, we
  obtain, for each $(n, \Delta)$-bounded $H$ with $m_2(H) \leq \theta$, a
  collection $\cX_H$ satisfying items \ref{eq:collectionSize},
  \ref{item:containersContain} and \ref{item:containersAreCloseToFFree} in that
  statement.
  Let
  \begin{equation*}
    \cX = \bigcup_H \cX_H
  \end{equation*}
  where the union ranges over all $(n, \Delta)$-bounded $H$ with
  $m_2(H) \leq \theta$.
  For each $G_i \in \cG_{n,\Delta,\theta}(N)$, let $X_i \in \cX$ be such that
  $G_i \subset X_i$, otherwise let $X_i = \emptyset$.
  Then, letting $X = \bigcup_{i=1}^t X_i$ and $J \subset [t]$ be the set
  of indices $j \in [t]$ such that
  $G_j \in \cT_{n, \Delta+1}(N)$, we conclude that
  $$
    G_0 := G \setminus X \subset \bigcup_{j \in J} G_j.
  $$
  For each $G_j$, with $j \in J$, let $U_j$ be such that $G_j[U_j]$ is
  $K_{\Delta+2}$-free and $|U_j| \geq N - n$.
  Now, if we define
  $$
    U = \bigcap_{j \in J} U_j
  $$
  then $G_0[U] \subset \bigcup_{j \in J} G_j[U]$ where each $G_j[U]$ is
  $K_{\Delta+2}$-free.
  This implies that $G_0[U]$ is $K_d$-free, for $d = R_t(\Delta + 2)$.

  Therefore, we have
  \begin{equation}
    \label{eq:boundByContainers}
    \PP( G \nrarrow H ) \le \PP \Big( \exists X_1, \ldots, X_t \in \cX \cup \{\emptyset\}: (G \setminus X)[U] \text{ is $K_d$-free} \Big),
  \end{equation}
  where again $X = \bigcup_{i=1}^t X_i$, and $U$, which depends on $G$ and $X$,
  satisfies $|U| \geq N - tn$.
  Our goal will now be to establish that this probability is sufficiently small
  for each possible choice of $X_1, \ldots, X_t \in \cX \cup \{\emptyset\}$.

  \Cref{stmt:containersForBddDegreeH}\ref{item:containersAreCloseToFFree}
  implies that each $X_i$ is $\alpha \tbinom{N}{2}$-close to
  $K_{\Delta+2}$-free, so let $X_i' \subseteq X_i$ be $K_{\Delta+2}$-free and
  let $X_i^* = X_i \setminus X_i'$ satisfy
  \begin{equation*}
    |E(X_i^*)| \leq \alpha \binom{N}{2}.
  \end{equation*}
  Further let
  \begin{equation*}
    X' = \bigcup_{i=1}^t X_i' \qquad \text{and} \qquad X^*
       = \bigcup_{i=1}^t X_i^*.
  \end{equation*}

  \begin{claim}
    \label{stmt:edgeDisjointCliqueCountEvent}
    If $(G \setminus X)[U]$ is $K_d$-free, then $G[U]$ contains at most
    $e(G \cap X^*)$ edge-disjoint copies of
    $K_{k / 8}$.
  \end{claim}

  \begin{claimproof}
    Let $U$ be as in the statement, $G_0 = G[U] \setminus X$ and
    $G' = G[U] \setminus X^*$.
    Further let $G_i' = G \cap X_i'$ be $K_{\Delta+2}$-free graphs for every
    $1 \leq i \leq t$, and therefore $G_1' \cup \cdots \cup G_t'$ is $K_d$-free.
    Observe then that
    \[
      G' \subseteq G_0 \cup \big( G_1' \cup \cdots \cup G_t' \big),
    \]
    and so $G'$ admits an edge colouring with $2$ colours with no monochromatic
    $K_d$, and therefore $K_{k / 8} \not \subset G'$ by choosing
    $k \ge 8 R_2(R_{t+1}(\Delta + 2))$.
    Now, $G[U]$ must contain at most $e(G \cap X^*)$ edge-disjoint copies of
    $K_{k/8}$, otherwise $G'$ would contain at least one such copy.
  \end{claimproof}

  Applying \Cref{stmt:edgeDisjointCliqueCountEvent} to bound the event in
  \eqref{eq:boundByContainers} for a fixed choice of $U$ and $X_1, \ldots, X_t$,
  we obtain
  \begin{equation}
    \label{eq:boundByEdgeDisjointCountEvent}
    \PP \Big( (G \setminus X)[U] \text{ is $K_d$-free} \Big) \le \PP \left( \underline{\#} K_{k/8}(G[U]) \le e(G \cap X^*) \right),
  \end{equation}
  where $\underline{\#} K_{k/8}(G[U])$ denotes the number of edge-disjoint
  copies of $K_{k/8}$ in $G[U]$.
  Observing that $\EE\big[ e(G \cap X^*) \big] \leq \alpha t p N^2$, we split
  the probability into
  \begin{equation}
    \label{eq:decompose}
    \PP \!\left( \underline{\#} K_{k/8}(G[U]) \leq e(G \cap X^*) \right)\!
    \le \PP \!\left( \underline{\#} K_{k/8}(G[U]) \leq k^2\alpha t pN^2 \right)\!
        + \PP\!\left( e(G \cap X^*) \ge k^2\alpha t pN^2 \right).
  \end{equation}
  Choosing $\alpha < 1/(8 t k^4)$ implies, by $N - tn \ge N/2$ and
  \Cref{stmt:disjointCliques}, that the first term in the right-hand side of
  \eqref{eq:decompose} is at most
  \begin{equation}
    \label{eq:cliqueDisjointProb}
    \PP \!\left( \underline{\#} K_{k/8}(G[U]) \le k^2\alpha t pN^2 \right)\! \le \exp\!\bigg( -\frac{pN^2}{16k^2} \bigg).
  \end{equation}

  Now, to bound the second term in \eqref{eq:decompose}, we use a simple
  decoupling argument, where we only count one edge from each clique.
  \begin{claim}
    \begin{equation}
      \label{eq:containerEdgeIntersectionProb}
      \PP\!\left( e(G \cap X^*) \ge k^2\alpha t pN^2 \right) \leq \exp\left( -\frac{\alpha p N^2}{2} \right).
    \end{equation}
  \end{claim}
  \begin{claimproof}
    Denote by $T_1, \ldots, T_s$ the $k$-cliques from the decomposition of $K_N$
    given by \Cref{def:GCnp} that intersect $X^*$, so that, in particular,
    \begin{equation}
      \label{eq:boundsInS}
      s \leq e(X^*) \leq s\binom{k}{2}.
    \end{equation}
    Fix one edge $e_i \in E(T_i \cap X^*)$ for each $i \in [s]$ and note that
    \[
      \PP(e_i \in E(G)) = \PP(T_i \subset G) = p.
    \]
    Moreover, since the events $\{T_i \subset G\}$ for all $i \in [s]$ are
    independent, the events $\{e_i \in E(G)\}$ for all $i \in [s]$ are also
    independent.
    Therefore, defining the random variable $Z$ to count the number of
    indices $i \in [s]$ such that $e_i \in E(G)$, we have that
    $Z \sim \text{Bin}(s,p)$ and, deterministically,
    \[
      Z \geq \frac{e(G \cap X^*)}{\binom{k}{2}}.
    \]
    Thus, we bound the probability in \eqref{eq:containerEdgeIntersectionProb}
    as
    \begin{equation*}
      \PP\!\left( e(G \cap X^*) \ge k^2\alpha t pN^2 \right)
      \leq \PP\Big( Z \geq 2\alpha t pN^2 \Big)
      \leq \exp\left( -\frac{\alpha p N^2}{2} \right),
    \end{equation*}
    where the last inequality follows from Chernoff's inequality by noting that
    \[
      \EE[Z] = ps \leq p e(X^*) \leq \alpha t p N^2,
    \]
    using \eqref{eq:boundsInS} for the first inequality.
  \end{claimproof}

  Substituting \eqref{eq:containerEdgeIntersectionProb} and
  \eqref{eq:cliqueDisjointProb} into \eqref{eq:decompose} yields
  \begin{equation}
    \label{eq:decomposeReplaceBack}
    \PP \!\left( \underline{\#} K_{k/8}(G[U]) \le e(G \cap X^*) \right)\!
    \le \exp\!\bigg( -\frac{pN^2}{16k^2} \bigg)
        + \exp\!\left( -\frac{\alpha p N^2}{2} \right)
    \le \exp\!\left( -\frac{\alpha p N^2}{4} \right)
  \end{equation}
  for every fixed $U$, with $|U| \geq N - tn$, and fixed choices of
  $X_1, \ldots, X_t \in \cX \cup \{\emptyset\}$.
  Taking a union bound over $U$ and over $X_1,\ldots,X_t$ in
  \eqref{eq:boundByEdgeDisjointCountEvent} and substituting
  \eqref{eq:decomposeReplaceBack}, we obtain
  \begin{equation}
    \label{eq:boundByContainersUB}
    \PP\!\Big( \exists X_1, \ldots, X_t \in \cX \cup \{\emptyset\} : (G \setminus X) [U] \text{ $K_d$-free} \Big) \le (2 |\cX|)^t 2^N \exp\!\left( -\frac{\alpha p N^2}{4} \right).
  \end{equation}
  Observe that, by \Cref{stmt:containersForBddDegreeH}\ref{eq:collectionSize},
  we have
  \begin{equation}
    \label{eq:finalContainerFamilySize}
    |\cX| \le \sum_H \big|\cX_H\big|
          \le n^{\Delta n} \exp(C N^{2-1 / \theta} (\log N)^3)
          \le \exp(2C N^{2-1 / \theta} (\log N)^3)
  \end{equation}
  as there are at most $n^{\Delta n}$ graphs $H$ which are $(n,\Delta)$-bounded.
  Finally, we substitute \eqref{eq:boundByContainersUB} and
  \eqref{eq:finalContainerFamilySize} in \eqref{eq:boundByContainers},
  \begin{equation*}
    \PP\big( G \nrarrow H \big)
    \le (2 |\cX|)^t 2^N \exp\!\left( -\frac{\alpha p N^2}{4} \right)
    \le \exp\!\left( 4 C t N^{2-1 / \theta} (\log N)^3 - \frac{\alpha p N^2}{4} \right)
    \le \exp\!\left( -\frac{\alpha p N^2}{8} \right)
  \end{equation*}
  where the last step is due to $p = C' N^{-1/\theta}(\log N)^3$ and $C'$
  being sufficiently large.
\end{proof}

\section*{Acknowledgements}

Part of the research leading to this work was carried out during visits of
G.~O.~Mota to IMPA, and during visits of Marcelo Campos to USP.

Marcelo Campos was supported by Serrapilheira (grant R-2412-51283) and by FAPERJ
(Proc.\ E09/2025 204.439/2025),
and Jo\~{a}o Pedro Marciano was supported by a FAPERJ Bolsa Nota 10.
G.~O.~Mota was supported by CNPq (420838/2025-2 and 315916/2023-0) and FAPESP
(2024/13859-4 and 2023/03167-5).
This study was financed in part by CAPES, Coordenação de Aperfeiçoamento de
Pessoal de Nível Superior, Brasil, Finance Code~001.

\section*{AI statement}

All of the ideas in this paper were developed by the authors without any use of
AI tools.
Once we had a complete draft of the manuscript, we used an LLM (Claude Opus 5.5)
to proofread it.

\def\bibfont{\footnotesize}
\printbibliography

\end{document}